\documentclass[reqno]{amsart}
\usepackage[T1]{fontenc}
\usepackage{lmodern}
\usepackage[english]{babel}
\usepackage{amsthm,amsmath,amssymb}
\usepackage{mathtools}
\usepackage{csquotes}
\usepackage{biblatex}
\usepackage[colorlinks=true,allcolors=black]{hyperref}
\usepackage{float}
\usepackage{textcomp}
\usepackage{graphicx}
\usepackage{subcaption}
\usepackage[export]{adjustbox}
\usepackage{microtype} 
\usepackage[table,xcdraw]{xcolor}
\usepackage{multirow}
\usepackage{enumitem}
\usepackage{algorithm}
\usepackage{algpseudocode}

\usepackage[width=\textwidth]{caption}

\usepackage{cellspace} 
\usepackage{titlesec} 
\titleformat{\section}[block]{\normalfont\large\bfseries}{\thesection.}{0.7em}{}
\titleformat{\subsection}[block]
  {\normalfont\normalsize\bfseries}{\thesubsection}{0.7em}{}
\titleformat{\subsubsection}[block]
  {\normalfont\normalsize\itshape}{\thesubsubsection}{0.7em}{}

\theoremstyle{plain}
\newtheorem{theorem}{Theorem}[section]
\newtheorem{lemma}[theorem]{Lemma}
\newtheorem{corollary}[theorem]{Corollary}
\newtheorem{proposition}[theorem]{Proposition}

\theoremstyle{definition}
\newtheorem{definition}[theorem]{Definition}
\newtheorem{assumption}[theorem]{Assumption}

\theoremstyle{remark}
\newtheorem{remark}[theorem]{Remark}

\newtheorem{claim}{Claim}
\usepackage{etoolbox}
\AtEndEnvironment{proof}{\setcounter{claim}{0}}

\usepackage[most]{tcolorbox}
\newenvironment{bremark}%
{
  \begin{tcolorbox}[
    colback=gray!10,
    arc=10pt,
    colframe=gray!20,
    boxrule=1pt
    ]
  \begin{remark}
}%
{
  \end{remark}
\end{tcolorbox}
}

\let\Re\undefined
\DeclareMathOperator{\Re}{\textrm{Re}}

\let\Im\undefined
\DeclareMathOperator{\Im}{\textrm{Im}}

\title{The Chebyshev method for stochastic volatility models}

\author[L. Guerini]{Lorenzo Guerini}
\email{lorenzo.guerini92@gmail.com}
\thanks{The author is an employee of ING. The views expressed and results presented in this paper are solely those of the author and do not represent the views of ING}

\date{\today}

\begin{document}


\begin{abstract}
	We develop the Chebyshev method, a new option pricing technique for the Heston stochastic volatility model, and any other stochastic volatility model with exponentially decaying characteristic function.
	Its key property is that it guarantees uniformly bounded pricing errors across all strikes, including extremely in-the-money and out-of-the-money options.
	The method also delivers high accuracy with few evaluations of the Heston characteristic function.

	Additionally, we derive an alternative formula for the Heston characteristic function that is stable as the vol-vol parameter  $\sigma\to 0$, and which enables a more straightforward computation of the Black--Scholes control volatility.
	These results improve pricing performance of the Heston model, regardless of the numerical method used for evaluation.
\end{abstract}

\maketitle

\section{Introduction}
\label{sec:introduction}

Option valuation under the Heston model\footnote{This is generally true for all stochastic volatility models with a (quasi) closed-form characteristic function. We focus on the Heston model for the sake of simplicity.} \cite{Heston1993ACS} typically requires the calculation of a Fourier transform \cite{Carr1999OptionVU}.
Practical applications, such as fitting the model to market prices, demand numerical methods that are fast, stable, and accurate across a wide range of strikes and maturities.
Because Fourier integrals are highly oscillatory, pricing extremely in-the-money (ITM) or out-of-the-money (OTM) options is challenging.
Inadequate methods can produce numerical artifacts, such oscillating call option prices for extremely OTM strikes.

Several methods have been proposed in the literature.
The Carr--Madan approach \cite{Carr1999OptionVU} uses the Fast Fourier Transform (FFT) to compute option prices on a grid of strikes, and introduces a damping parameter $\alpha$ to improve the convergence Heston's original formula \cite{Heston1993ACS}.
Many variants of this method stem from different choices of the damping parameter.
If $\alpha=-1/2$ we obtain the simple Lewis formula \cite{Lewis2001OptionFormula}.
The choices $\alpha=-1$ and $\alpha=0$ were studied by Attari \cite{Attari2004OptionPU} and Joshi--Yang \cite{Joshi2011FourierTO}, respectively.
A procedure to find the optimal value of $\alpha$, which allows for pricing extremely out-of-the-money options, is described in \cite{LordKahl2007SemiAnalOpt}.

Kilin \cite{Kilin2011AcceleratingTC} showed that simple quadrature methods can outperform FFT-based methods, as they require fewer function evaluations to achieve a given pricing accuracy.
Furthermore, caching characteristic function evaluations enables faster pricing across multiple strikes.
Different quadrature methods have been proposed, including the simple trapezoidal method \cite{AndersenPiterbag2010IRM}, the Gauss--Laguerre quadrature \cite{Joshi2011FourierTO} and an adaptive Gauss--Lobatto method \cite{KahlJackel2005NotSoComplexHeston, LordKahl2007SemiAnalOpt}.

In general, quadrature methods are not robust for extreme ITM or OTM strikes, due to high oscillations of Fourier integrals.
This is not the case for the Filon--type quadrature methods of Le Floch \cite{LeFloch2019Filon}.
These are variants of the Filon and Flinn quadrature methods, based on different adaptive quadrature schemes.
The main drawback of these methods is that adaptive algorithms are typically slower than non-adaptive algorithms.

Finally, the COS method of Fang and Oosterlee \cite{FangOosterlee2009COS} has several advantages over other methods: exponential convergence for smooth densities, simple and fast implementation, and the possibility to compute multiple strikes simultaneously via the FFT\footnote{As for other FFT methods, these strikes depend on the model parameters and cannot be  freely chosen.}.
Its main drawback is that it requires careful selection of the truncation range \cite{Junike2022TruncationCOS}, and that it always produces prices which are periodic in log-strike.
Therefore, prices for some extremely ITM or OTM strikes will be inaccurate, simply because real option prices are not periodic in log-strike.
Moreover, even though convergence is exponential, quadrature methods still outperform the COS method when using only a few function evaluations, as shown in section \ref{sec:numericalresults}.

In this paper, we introduce the \textit{Chebyshev method}\footnote{Similarly to \cite{FangOosterlee2009COS}, the Cosine series expansion plays a central role in the method. The name Chebyshev method was chosen to avoid confusion with the COS method, as Cosine series expansion is fundamentally equivalent to a Chebyshev polynomial expansion.} for evaluating the half-range Fourier transform of a complex function with exponential decay.
When used to price options under the Heston model, or any other stochastic volatility model whose characteristic function decays exponentially, the method accurately estimates prices across the entire log-strike spectrum, including extremely ITM and OTM strikes.
Its main result is an uniform (i.e., strike-independent) pricing error bound, derived in \eqref{eq:uniform_pricing_bound}.
Additionally, the method uses uniformly spaced evaluation points, and is therefore simple to implement without adaptive point selection.
Finally, the method performs well even when a limited number of evaluation points are used.

The paper is organized as follows.
In Section~\ref{sec:framework}, we discuss the properties of the Heston model, including the Black--Scholes control variate technique, discussed in Section~\ref{sec:control_variate}.
Section~\ref{sec:characteristic} presents an alternative formula for the Heston characteristic function, which is more stable than \cite{Albrecher2006TheLH} in the Black--Scholes limit $\sigma\sim 0$, and shows how it can be used to select the control variate volatility introduced above.
In this section we also study the regularity of the characteristic function and refine \cite[Lemma 3.1]{LordKahl2007SemiAnalOpt}.
Section~\ref{sec:chebapprox} introduces the Chebyshev quadrature method for evaluating the half-range Fourier Transform of a complex function with exponential decay.
The method is used in Section~\ref{sec:hestonchebyshev} to price options under the Heston model, and Section~\ref{sec:practical_implementation} summarizes the resulting pricing algorithm and discusses its computational cost.
Section~\ref{sec:numericalresults} analyses the performance of the Chebyshev method by comparing it to other established methods, including Quadrature~\cite{Kilin2011AcceleratingTC}, COS~\cite{FangOosterlee2009COS}, and Filon~\cite{LeFloch2019Filon}.
Finally, Section~\ref{sec:conclusion} summarizes our findings and discusses possible directions for future research.

\textbf{Acknowledgments} We thank Professor Kees Oosterlee for his helpful suggestions on the numerical analysis and presentation of this paper. We also thank Yonas Khanna and Han Peters for reviewing the manuscript and for their valuable comments and suggestions.

\section{Heston Option Pricing Framework}
\label{sec:framework}

\subsection{Option pricing under Heston dynamics}
\label{sec:background}

The Heston stochastic volatility model \cite{Heston1993ACS} for an asset $S_t$ is described by the following system of stochastic differential equations:
\begin{equation}
	\label{eq:heston}
	\begin{aligned}
		\frac{dF_{t, T}}{F_{t, T}} & =\sqrt{v_t}dW_{1,t}                                 \\
		dv_t                       & =\kappa (\theta - v_t)dt + \sigma\sqrt{v_t}dW_{2,t} \\
		dW_{1,t}dW_{2,t}           & =\rho dt.
	\end{aligned}
\end{equation}
Here $F_{T,t}=S_te^{\int_t^Tr_\tau d\tau}$ denotes the value of a forward contract on an underlying asset $S_t$ expiring at $T$.
Throughout this paper we will work with the following assumptions on parameters and variables of the Heston model, unless otherwise specified.
These assumptions allow us to exclude degenerate or uninteresting cases of the Heston model.
\begin{assumption}
	\label{ass:heston_params_assumption}
	Parameters and variables used by the Heston model satisfy
	\begin{align*}
		\kappa, \theta, v_0 \ge 0 &  & \sigma, T > 0 &  & |\rho| \le 1 &  & v_0 + \kappa\theta T > 0.
	\end{align*}
\end{assumption}

Heston \cite{Heston1993ACS} was the first to show that, if the parameters of the model are constant, then the characteristic function
\[
	\phi(\omega)=\mathbb{E}\left[e^{i\omega X_T}\right]\quad \text{where}\quad X_t=\log(F_{T,t}/F_{T,0})
\]
admits a closed-form expression.
Here $\mathbb E$ denotes the expectation in the forward measure.
We remark that $F_{T,t}$ is a martingale with respect to the forward measure, and thus that $\phi(-i)=1$.

The original formulation of the Heston characteristic function \cite{Heston1993ACS} is numerically unstable in certain regions of the parameter space, due to discontinuities in the complex logarithm.
For this reason, the Gatheral formulation of the Heston characteristic function is often preferred, see \cite{Albrecher2006TheLH}, as this formulation is numerically stable on the entire parameter space.
\begin{equation}
	\label{eq:gatheral}
	\begin{split}
		\log\phi(\omega) & = \frac{\kappa\theta}{\sigma^2}\left((c - d)T - 2\log\frac{1-Ge^{-dT}}{1-G}\right)+\frac{v_0}{\sigma^2}\frac{1-e^{-dT}}{1-Ge^{-dt}}(c - d) \\
		c                & =\kappa - i\rho\sigma \omega                                                                                                               \\
		d                & =\sqrt{c^2+\omega(\omega + i)\sigma^2}                                                                                                     \\
		G                & =\frac{c - d}{c + d}.
	\end{split}
\end{equation}
Note that in the formula above, we take the principal branches of the square root and of the logarithm.

The \emph{strip of regularity} of the Heston model is the largest set in $\mathbb C$ of the form $S_X=\{z\in\mathbb C: a^*_- < \Im z < a^*_+\}$, for some $a^*_- < 0 < a^*_+$, such that the function $\phi$ exists and is holomorphic in $S_X$.
The following corollary is an immediate consequence of Proposition~\ref{prop:holo_extend}, and shows that this strip strictly contains the segment $i[-1, 0]$.
The result is an improvement of \cite[Lemma 3.1]{LordKahl2007SemiAnalOpt} for the case $\kappa=\sigma\rho$.

\begin{corollary}
	\label{cor:strip_regularity}
	The strip of regularity of the Heston model satisfies $a^*_- < -1$ and $a^*_+> 0$.
\end{corollary}

Thanks to the close-form expression for the Heston characteristic function, european call option prices under the Heston model can be calculated using the Carr--Madan formula \cite{Carr1999OptionVU} (see also \cite{Floch2014FourierIA}):
\begin{equation}
	\label{eq:carr_madan}
	\begin{split}
		C(F, K, T)    & = R_{\alpha}(F, K) - F \frac{e^{-\alpha x}e^{-rT}}{\pi}\int_0^\infty \Re\left(e^{-iux}\frac{\phi(u - (\alpha + 1)i)}{(u - (\alpha + 1)i)(u - \alpha i)}\right)du \\
		R_\alpha(F,K) & =e^{-rT}(F\cdot H(\alpha) - K \cdot H(\alpha + 1))                                                                                                               \\
		H(\xi)        & = 1_{\xi<0} + 1/2 \cdot 1_{\xi = 0}.
	\end{split}
\end{equation}
The pricing formula for put options is obtained via put-call parity and is not reported here.
In the formula above, we write $x=\log(K/F)$\footnote{We use the convention $x=\log(K/F)$ as in \cite{Attari2004OptionPU} and \cite{Floch2014FourierIA}.
	Be aware that alternative conventions, e.g., $x=\log(K)$ in \cite{Carr1999OptionVU} or $x=\log(F/K)$ in \cite{FangOosterlee2009COS}, are sometimes used.},
and $\alpha$ is the damping parameter.

For computational purposes, choosing $\alpha=0$ is sensible \cite{Joshi2011FourierTO}, as it implies that $e^{-\alpha x}=1$.
Therefore, numerical errors which emerge in the calculation of the integral in \eqref{eq:carr_madan} are not amplified as $|x|\to\infty$.

\subsection{Stable characteristic function}

\label{sec:bs}
\label{sec:characteristic}

In the limit $\sigma\to0$ the Heston model \eqref{eq:heston} becomes a Black--Scholes model with time-dependent but deterministic volatility.
However, expression \eqref{eq:gatheral} contains a term $\sigma^{-2}$ which may cause unstable behaviour for small values of $\sigma$.

In Theorem \ref{theo:characteristic_stable} we derive an alternative expression of \eqref{eq:gatheral}, which is stable as $\sigma\to 0$.
Alternative formulations which are well-defined in a neighbourhood of the origin also exist (see \cite{BanoRollin2010DensityLogSpot} and \cite{Cui2017FullFastCalibHeston}).
Since in this paper we only need to calculate the Heston characteristic function for $\Re\omega > 0$, the formulation presented in this section is preferred.
Theorem \ref{theo:characteristic_stable} has the additional advantage of providing a direct way to compute the volatility of the Black--Scholes control variate, introduced in section~\ref{sec:control_variate}.

In Propositions \ref{prop:non_zero} and \ref{prop:bound_kappa}, contained in the Appendix, we provide tools which guarantee that the expression of the Heston characteristic function in Theorem \ref{theo:characteristic_stable} is well-behaved.
The proofs of the theorem is a direct consequence of Proposition \ref{prop:holo_extend} and simple manipulations of \eqref{eq:gatheral}.
Its proof is therefore not reported.

\begin{theorem}
	\label{theo:characteristic_stable}
	Let $\phi$ be the characteristic function of the Heston model.
	The function
	\[
		\xi(\omega) := \frac{\log\phi(\omega)}{\omega(\omega + i)}
	\]
	can be holomorphically extended to the domain  $\mathbb C \setminus i((-\infty, a_-] \cup [a_+, \infty))$ for some $a_- < -1$ and $a_+ > 0$.
	If $\Re\omega > 0$, the function $\xi$ can be written
	\[
		\xi(\omega)= \frac{\kappa\theta}{c+d}\left(h_3 h + d h_2 \right) -v_0\frac{h}{2 + (c-d)h}.
	\]
	\begin{align*}
		c   & =\kappa - i\rho\sigma \omega                                                            \\
		d   & =\sqrt{c^2+\omega(\omega + i)\sigma^2}                                                  \\
		h   & = T H_1(-dT)                           &  & with &  & H_1(z) = \frac{e^z-1}{z}          \\
		h_2 & = - T^2 H_2(-dT)                       &  & with &  & H_2(z) =\frac{e^z - 1 - z}{z^2}   \\
		h_3 & = H_3\left(\frac{(c-d)h}{2}\right)     &  & with &  & H_3(z)=\frac{\log(1 + z) - z}{z}.
	\end{align*}
\end{theorem}

\begin{bremark}
	\label{remark:sigma0}
	Assume that $\kappa > 0$.
	In this case we can directly set $\sigma=0$ in the expression for $\xi$, and observe that the expression of $\xi$ becomes a constant
	\[
		\xi(\omega) = \frac{\theta}{2}\frac{1-e^{-\kappa T} - \kappa T}{\kappa} - \frac{v_0}{2}\frac{1-e^{-\kappa T}}{\kappa}.
	\]
	In the limit $\kappa\to 0$, the expression above allows us to recover the characteristic function of the standard Black--Scholes model.
\end{bremark}

\begin{bremark}
	The functions $H_1$ and $H_2$ are entire, while $H_3$ is holomorphic near the origin.
	It follows that the quantities $h$ and $h_2$ are well-defined as long as $d$ is well-defined.
	While $h_3$ is well-defined as long as $1 + (c-d)h/2\not\in \mathbb{R}^{-}_0$.
	Near the origin, one needs to calculate these functions via series expansion in order to prevent numerical cancellations.
\end{bremark}

\subsection{Control variate formula}

\label{sec:control_variate}
If $\alpha=0$ or $\alpha=-1$, then the Fourier transform in \eqref{eq:carr_madan} has a singularity at $u=0$.
Using a Black--Scholes control variate is a common technique to remove this singularity and thus improve the numerical stability of the pricing formula \eqref{eq:carr_madan}.
We refer to \cite{Joshi2011FourierTO} for more details.

Given a Black--Scholes volatility $\sigma_{BS}\ge0$, we define the function
\begin{equation}
	\label{eq:integrand}
	\psi_\alpha(u) = \dfrac{\phi(u - (\alpha + 1)i) - \phi_{BS}(u - (\alpha + 1)i)}{(u - (\alpha + 1)i)(u - \alpha i)}.
\end{equation}
The asymptotic behavior of $\psi_\alpha(u)$ is discussed in detail in Appendix \ref{sec:asymptotic_decay}.

Call and put option prices under the Heston model can be expressed as
\begin{equation}
	\label{eq:heston_control}
	\begin{split}
		C(F, K, T) & = C_{BS}(F, K, T) - F\frac{e^{-\alpha x} e^{-rT}}{\pi}\int_0^\infty\Re\left(e^{-iux}\psi_\alpha(u)\right)du \\
		P(F, K, T) & = P_{BS}(F, K, T) - F\frac{e^{-\alpha x} e^{-rT}}{\pi}\int_0^\infty\Re\left(e^{-iux}\psi_\alpha(u)\right)du \\
		x          & =\log(K/F),
	\end{split}
\end{equation}
where $C_{BS}$ and $P_{BS}$ denote Black--Scholes call and put option prices with volatility $\sigma_{BS}$.

By Lemma \ref{lem:negative_xi}, the function $\xi$ is non-positive along the imaginary axis in its strip of regularity.
Let $\alpha_\mp = 1 - a_\pm$ and choose a damping parameter $\alpha\in(\alpha_-, \alpha_+)$ (see \cite{Carr1999OptionVU}).
We can then define the \textit{Black--Scholes control volatility} as the non-negative real number
\begin{equation}
	\label{eq:bscontrol_definition}
	\sigma_{BS} = \sqrt{-\frac{2\xi(-(\alpha + 1) i)}{T}}.
\end{equation}

\begin{bremark}
	If $\alpha=-1$, the Black--Scholes control volatility is given by
	\[
		\sigma^2_{BS}= v_0\frac{1- e^{-\kappa T}}{\kappa T} - \theta \frac{1 - e^{-\kappa T} - \kappa T}{\kappa T}.
	\]
	This value corresponds to the volatility of the time-dependent Black--Scholes model obtained by setting $\sigma=0$ in the Heston model.

	On the other hand if $\alpha=0$ and we write $\delta=\kappa-\rho\sigma$, then we have that
	\[
		\sigma^2_{BS} = v_0\frac{1-e^{-\delta T}}{\delta T} - \kappa\theta \frac{1 - e^{-\delta T} - \delta T}{\delta ^2 T}.
	\]
\end{bremark}

If $\sigma_{BS}$ is chosen as in~\eqref{eq:bscontrol_definition} then $\psi_\alpha(0)=0$.
However, thanks to the choice of the Black--Scholes control variate, we get a stronger rate of decay for $u\to 0$, as shown by the following proposition.
The result ensures better convergence of the integrand in~\eqref{eq:heston_control}.
The proof is given in Appendix \ref{sec:proof_of_proposition_ref_prop_limit_zero}.

\begin{proposition}
	\label{prop:limit_zero}
	If $\sigma_{BS}$ is given by \eqref{eq:bscontrol_definition}, then $\psi_\alpha(0)=0$.
	Furthermore, for every $x\in\mathbb R$ the function
	\[
		\Psi(u) = \Re\left(e^{-iux}\psi_\alpha(u)\right)
	\]
	vanishes to first order at $u=0$\footnote{This means that $I(0)= I'(0)=0$.}.
\end{proposition}

\section{The Chebyshev Method}
\label{sec:chebyshev}

\subsection{Half-range Fourier transform}
\label{sec:chebapprox}
In this section we present the \emph{Chebyshev method}, a new technique for the numerical estimation of the \textit{Half-Range Fourier Transform} of a complex-valued function $f:[0, +\infty)\to\mathbb C$ with exponential decay.
This formula will be used in Section \ref{sec:hestonchebyshev} for the numerical estimation of Heston option prices \eqref{eq:heston_control}.
The main results of this section are Theorems \ref{theorem:chebyshev_fourier_week} and \ref{theorem:chebyshev_fourier}, which are a consequence of the following result
\footnote{We write $\vartheta$ for the angular variable, reserving $\theta$ for the Heston parameter in section~\ref{sec:hestonchebyshev}.}.

\begin{proposition}
	\label{prop:chebyshev_integral}
	For every integer $n\ge 0$ and every $\omega\in\mathbb C$ with $\Re(\omega) > -1 / 2$, we have that
	\begin{equation}
		\label{eq:cheby_int}
		\begin{aligned}
			I_n(\omega) & : = \int_0^\pi\cos(n\vartheta)\left(\frac{1+\cos\vartheta}{2}\right)^\omega d\vartheta \\
			            & = \frac{\pi}{4^\omega (2\omega + 1)B(\omega + n + 1, \omega - n + 1)},
		\end{aligned}
	\end{equation}
	where $B$ is the Beta function and its reciprocal is understood by analytic continuation at poles of $B$.
\end{proposition}
\begin{proof}
	This is a special case of the classical cosine--beta integral \cite[Eq.~5.12.5]{NISTDLMF},
	\[
		\int_0^{\pi/2}(\cos t)^{a-1}\cos(bt)\,dt
		=\frac{\pi}{2^a a B\left(\frac{a+b+1}{2},\frac{a-b+1}{2}\right)}.
		\qquad \Re(a)>0.
	\]
	The formula is valid for complex $a$ with the powers defined using the real logarithm of their positive bases.
	With the substitution $\vartheta=2t$, followed by $a=2\omega+1$ and $b=2n$, we obtain
	\begin{align*}
		I_n(\omega)
		 & =2\int_0^{\pi/2}\cos(2nt)(\cos t)^{2\omega}\,dt                \\
		 & =\frac{2\pi}{2^{2\omega+1}(2\omega+1)B(\omega+n+1,\omega-n+1)} \\
		 & =\frac{\pi}{4^\omega(2\omega+1)B(\omega+n+1,\omega-n+1)}.
	\end{align*}
	The condition $\Re(a)>0$ is exactly $\Re(\omega)>-1/2$, which also guarantees absolute convergence of the integrals.
\end{proof}

The following result provides a fast recursive formula for calculating the sequence of $I_n(\omega)$ given the initial point $I_0(\omega)$.
\begin{corollary}
	The following recursive formula for \eqref{eq:cheby_int} holds
	\begin{equation}
		\label{eq:cheby_int_recursive}
		I_n(\omega) = I_{n-1}(\omega)\frac{\omega - n + 1}{\omega + n}.
	\end{equation}
\end{corollary}
\begin{proof}
	This follows from the fundamental property $\Gamma(z+1)=z\Gamma(z)$ and the relationship between Gamma and Beta functions.
\end{proof}

Let $f:\mathbb R^+\to\mathbb{C}$ be a complex-valued function and $c>0$.
We define the following functions
\begin{equation}
	\label{eq:change_of_variable}
	\begin{aligned}
		\lambda(t)   & := -\frac{1}{c}\log\left(\frac{1+t}{2}\right)                                                                    \\
		g(t)         & :=\begin{dcases}
			                 0                                                                 & \text{if } t=\pm 1 \\
			                 \frac{1}{2c}f\left(\lambda(t)\right)e ^{c \lambda(t)}\sqrt{1-t^2} & \text{otherwise}
		                 \end{dcases} \\
		h(\vartheta) & := g(\cos\vartheta).
	\end{aligned}
\end{equation}

Consistently with the notation used in \cite{Katznelson2004} we write $\mathbb T = \mathbb R / 2\pi\mathbb Z$ and write $\mathbb L^1(\mathbb T)$ for the space of complex-valued integrable functions on $\mathbb T$ with norm
\[
	\Vert f\Vert_{\mathbb L^1}=\frac{1}{2\pi}\int_0^{2\pi}|f(\vartheta)|d\vartheta.
\]
Note that there is a clear correspondence between complex-valued functions on $\mathbb T$ and $2\pi$-periodic functions on $\mathbb R$.

\begin{theorem}
	\label{theorem:chebyshev_fourier_week}
	Let $f:\mathbb R^+\to\mathbb{C}$ be a complex-valued function and $c>0$ such that $h \in L^1(\mathbb T)$, where $h$ is given by \eqref{eq:change_of_variable}.
	Let $a \in\mathbb C^{N+1}$ and define
	\[
		h_a(\vartheta) := \sum_{n=0}^N a_n \cos(n\vartheta).
	\]
	Then for any $\omega\in \mathbb R$ the Half-Range Fourier Transform of $f$ satisfies
	\begin{equation}
		\label{eq:continuous_bound}
		\left|
		\int_0^{+\infty}e^{-i\omega x}f(x)dx - \sum_{n=0}^{N} a_n I_n(i\omega /c) \right|\le \pi \left\Vert h - h_a \right\Vert_{\mathbb L^1}.
	\end{equation}
\end{theorem}
\begin{proof}
	By applying the change of variables $\lambda$ given by \eqref{eq:change_of_variable}, we obtain
	\begin{align*}
		\int_0^{+\infty}e^{-i\omega x}f(x)dx & =\int_{-1}^{1}\frac{1}{2c}f\left(\lambda(t)\right)e ^{c \lambda(t)} \left(\frac{1+t}{2}\right)^{i\omega / c}dt \\
		                                     & =\int_{-1}^1 \frac{g(t)}{\sqrt{1-t^2}} \left(\frac{1+t}{2}\right)^{i\omega / c}dt                              \\
		                                     & =\int_0^{\pi}h(\vartheta)\left(\frac{1+\cos\vartheta}{2}\right)^{i\omega / c} d\vartheta.
	\end{align*}
	As a consequence of Proposition \ref{prop:chebyshev_integral}, we have that
	\[
		\int_0^{\pi}h_a(\vartheta)\left(\frac{1+\cos\vartheta}{2}\right)^{i\omega / c} d\vartheta = \sum_{n=0}^N a_nI_n(i\omega/c).
	\]
	Therefore, we have
	\begin{equation}
		\label{eq:change_var_int}
		\int_0^{+\infty}e^{-i\omega x}f(x)dx - \sum_{n=0}^{N} a_n I_n(i\omega /c) = \int_{0}^{\pi}(h -  h_a)(\vartheta)\left(\frac{1+\cos\vartheta}{2}\right)^{i\omega / c}d\vartheta.
	\end{equation}
	Finally, the result follows from the symmetry
	$(h - h_a)(\vartheta) = (h - h_a)(2\pi-\vartheta)$, and the fact that
	\[
		\left|\left(\frac{1+\cos\vartheta}{2}\right)^{i\omega / c}\right|=1.
	\]
\end{proof}

\begin{bremark}
	If $f(x)e^{cx}\in \mathbb L^{\infty}(\mathbb R^+, \mathbb C)$ then
	\[
		\Vert h\Vert_{\mathbb L^1} \le \frac{1}{\pi c}\Vert fe^{c\cdot x}\Vert_{L^\infty},
	\]
	and $f$ satisfies the assumptions of Theorem \ref{theorem:chebyshev_fourier_week}.
	In particular, if $c$ is given by \eqref{eq:scale} the function $\psi_\alpha$ given by \eqref{eq:integrand} satisfies the assumptions of the Theorem.
\end{bremark}

The theorem above can be improved under the assumption that the function $h$ satisfies stricter regularity conditions.

We recall the following definition (see \cite[Section I.6]{Katznelson2004})

\begin{definition}
	A $2\pi$-periodic function has an absolutely convergent Fourier series  if
	\[
		\Vert f\Vert_{\mathcal A(\mathbb T)} :=\sum_{-\infty}^{+\infty}|\hat{f}(n)| < \infty,
	\]
	where the n\textsuperscript{th}
	Fourier coefficient $\hat{f}(n)$ is given by
	\[
		\hat{f}(n)=\frac{1}{2\pi}\int_0^{2\pi}f(\vartheta)e^{i\vartheta n}d\vartheta.
	\]
	The space of all functions with absolutely convergent Fourier series is denoted by $\mathcal A(\mathbb T)$, and it is also known as the Wiener Algebra.
\end{definition}

The space $\mathcal A(\mathbb T)$ equipped with the norm $\Vert\cdot \Vert_{\mathcal A(\mathbb T)}$ is a Banach Algebra.
Furthermore, one can show that $\mathcal A(\mathbb T)\subset C(\mathbb T)$, where $C(\mathbb T)$ is the space of continuous $2\pi$-periodic functions.

\begin{theorem}
	\label{theorem:chebyshev_fourier}
	Let $f:\mathbb R^+\to\mathbb{C}$ be a complex-valued function and $c>0$ such that $h \in \mathcal A(\mathbb T)$, where $h$ is given by \eqref{eq:change_of_variable}.
	Let $a \in\mathbb C^{N+1}$ and define
	\[
		h_a(\vartheta) := \sum_{n=0}^N a_n \cos(n\vartheta).
	\]
	Then $h- h_a \in \mathcal A(\mathbb T)$ and for any $\omega\in\mathbb R$
	\begin{equation}
		\label{eq:c1_bound}
		\left|
		\int_0^{+\infty}e^{-i\omega x}f(x)dx - \sum_{n=0}^{N} a_n I_n(i\omega /c) \right|\le |I_0(i\omega/c)|\cdot \Vert h -  h_a \Vert_{\mathcal A(\mathbb T)}.
	\end{equation}
\end{theorem}
\begin{proof}
	The Fourier coefficients of $h_a$ are $a_0$ for $n=0$, $a_{|n|}/2$ for $1\le |n|\le N$, and $0$ for $|n| > N$.
	It follows that $h_a \in \mathcal A(\mathbb T)$, and therefore that $h- h_a \in \mathcal A(\mathbb T)$.

	Let $\hat\xi(\omega; n)$ be the Fourier coefficients of the function $\xi(\omega;\vartheta) = \left(\frac{1 + \cos\vartheta}{2}\right)^{i\omega /c}$, seen as a function of $\vartheta$.
	By the symmetry $\xi(\omega;2\pi - \vartheta) = \xi(\omega;\vartheta)$ we have $\hat\xi(\omega; -n) = \hat\xi(\omega; n)$.
	Furthermore, as a consequence of Proposition \ref{prop:chebyshev_integral} we have that
	\[
		\hat\xi(\omega; n) = \frac{1}{\pi}I_{|n|}(i\omega / c).
	\]

	Let $\beta_n$ be the Fourier coefficients of $h-h_a$.
	By \eqref{eq:change_var_int} and by Parseval's theorem we obtain that
	\begin{equation}
		\label{eq:parseval_derivation}
		\begin{split}
			\int_0^{+\infty}e^{-i\omega x}f(x)dx - \sum_{n=0}^{N} a_n I_n(i\omega /c) & = \frac{1}{2}\int_0^{2\pi} (h(\vartheta) - h_a(\vartheta)) \left(\frac{1 + \cos\vartheta}{2}\right)^{i\omega /c}d\vartheta \\
			                                                                          & =\pi\sum_{n=-\infty}^\infty \hat\xi(\omega; n) \beta_n                                                                     \\
			                                                                          & =\sum_{n=-\infty}^\infty I_{|n|}(i\omega / c) \beta_n.
		\end{split}
	\end{equation}
	Using the recursive formula \eqref{eq:cheby_int_recursive}, one can show that $|I_n(i\omega/c)| \le |I_0(i\omega/c)|$, which implies that
	\begin{equation*}
		\left|\sum_{n=-\infty}^\infty I_{|n|}(i\omega / c) \beta_n\right| \le |I_0(i\omega/c)|\cdot \Vert h - h_a \Vert_{\mathcal A(\mathbb T)}.
	\end{equation*}
\end{proof}

\begin{bremark}
	Given $y\in \mathbb R$, the Gamma function satisfies
	\[
		|\Gamma(iy)|^2 = \frac{\pi}{y\sinh(\pi y)}.
	\]
	This implies that $I_0(i\omega/c)$ has asymptotic behaviour
	\[
		|I_0(iy)| \approx \sqrt{\frac{\pi}{|y|}}.
	\]
	Therefore, the right-hand side of \eqref{eq:c1_bound} converges to $0$ as $|\omega|\to \infty$. This shows that \eqref{eq:c1_bound} gives a stronger control on the decay of the error than \eqref{eq:continuous_bound}.
\end{bremark}

\begin{bremark}
	By \eqref{eq:cheby_int_recursive}, the ratios $I_n(i\omega/c)/I_0(i\omega/c)$ are bounded in modulus by one and tend to one as $\omega\to\infty$.
	Under the assumptions of Theorem \ref{theorem:chebyshev_fourier}, dominated convergence in \eqref{eq:parseval_derivation} therefore gives
	\[
		\lim_{\omega\to\infty}
		\frac{\int_0^{+\infty}e^{-i\omega x}f(x)dx - \sum_{n=0}^{N} a_n I_n(i\omega /c)}{I_0(i\omega / c)}
		= h(0)-h_a(0).
	\]
	If $h(0)\ne h_a(0)$, the decay order  $|I_0(i\omega / c)| = O\left(\sqrt{c / |\omega}\right)$ in \eqref{eq:c1_bound} is therefore sharp.
\end{bremark}

\subsection{Application to Heston}
\label{sec:hestonchebyshev}

In this section we will work with the following assumptions on the correlation parameter $\rho$ of the Heston model.
Note that the assumption $|\rho| < 1$ is stricter than Assumptions \ref{ass:heston_params_assumption}.

\begin{assumption}
	\label{ass:heston_params_assumption_strong}
	Parameters and variables used by the Heston model satisfy
	\begin{align*}
		\kappa, \theta, v_0 \ge 0 &  & \sigma, T > 0 &  & |\rho| < 1 &  & v_0 + \kappa\theta T > 0.
	\end{align*}
\end{assumption}

Let $\alpha\in(\alpha_-, \alpha_+)$, where $\alpha_\mp = 1 - a_\pm $, and $a_\pm$ are given by Theorem \ref{theo:characteristic_stable}.
Write $\psi_\alpha$ as in \eqref{eq:integrand}, and note that the integral in \eqref{eq:heston_control} is the real part of the Half-Range Fourier Transform of the function $\psi_\alpha$.

Similarly to \eqref{eq:scale}, given $0< \mu \le 1$ we define
\begin{equation}
	\label{eq:scale_mu}
	c = \min\left(\mu \cdot \frac{v_0 + \kappa \theta T}{\sigma}\sqrt{1-\rho^2}, \sigma_{BS}\sqrt{\frac{T}{2}}\right)
\end{equation}
so that $\psi_\alpha(u) =O(e^{-cu}u^{-2})$.
Following the approach in \ref{sec:chebapprox}, let $h:\mathbb T\rightarrow\mathbb C$ be given as in \eqref{eq:change_of_variable} where we set $f=\psi_\alpha$.
In order to apply Theorem \ref{theorem:chebyshev_fourier} to the function $\psi_\alpha$, we first need to analyse the regularity of $h$.

\begin{lemma}
	We have $h\in C^1(\mathbb T)$.
\end{lemma}
\begin{proof}
	Write
	\[
		\hat\psi(\omega) = \frac{\phi(\omega) - \phi_{BS}(\omega)}{\omega(\omega + i)}.
	\]
	Thanks to the choice of the Black--Scholes control volatility, we have that
	\[
		\phi(-(\alpha + 1)i) = \phi_{BS}(-(\alpha + 1)i).
	\]
	Therefore, $\hat\psi$ is holomorphic in an open neighbourhood of the line $\Im z = - (\alpha + 1) i$, and thus $h\in C^{\infty}(\mathbb T \setminus \{\pi\})$.
	The result of the lemma is true as long as we can show that $h'$ is continuous at $\pi$.

	Let $\hat \lambda (\vartheta) = c^{-1} \log(2/(1 + \cos\vartheta))$ so that the function $h$ can be written as
	\[
		h(\vartheta) = \frac{1}{2c}\psi_\alpha(\hat\lambda(\vartheta))e^{c\hat\lambda(\vartheta)}|\sin(\vartheta)|.
	\]
	For $\vartheta \in (0, \pi)$, the derivative of $h$ is given by
	\begin{equation}
		\label{eq:h_deriv_explicit}
		\begin{split}
			2c \, h'(\vartheta) & =\frac{d}{d\vartheta}\left(\psi_\alpha(\hat\lambda(\vartheta))e^{c\hat\lambda(\vartheta)}\sin\vartheta\right)                                                                                                                                             \\
			                    & = \psi_\alpha'(\hat \lambda (\vartheta))e^{c\hat\lambda(\vartheta)}\frac{\sin^2 \vartheta}{c(1 + \cos\vartheta)} + \psi_\alpha(\hat\lambda(\vartheta))e^{c\hat\lambda(\vartheta)}\left(\frac{\sin^2 \vartheta}{1 + \cos\vartheta} + \cos\vartheta\right).
		\end{split}
	\end{equation}
	Note that $\sin^2\vartheta/(1 + \cos\vartheta)$ is continuous on $\mathbb T$.
	Let $\xi$ be given as in Theorem \ref{theo:characteristic_stable}.
	Write $\omega_u := u - (\alpha + 1)i$.
	The following asymptotic behaviours for $\xi$ and its derivative hold for $u\to\infty$, this can be shown by explicit calculation
	\begin{align*}
		\xi(\omega_u)  & \sim -\frac{v_0 + \kappa \theta T}{\sigma}\left(\sqrt{1 - \rho^2} + i\rho\right) u^{-1} \\
		\xi'(\omega_u) & \sim \frac{v_0 + \kappa \theta T}{\sigma}\left(\sqrt{1 - \rho^2} + i\rho\right) u^{-2}.
	\end{align*}
	By Proposition \ref{prop:limit_infty} it follows that (see also \cite{KahlJackel2005NotSoComplexHeston} and \cite{LordKahl2007SemiAnalOpt})
	\begin{align*}
		\phi'(\omega_u)      & = \phi (\omega_u)\left((2\omega_u + i)\xi(\omega_u) + \omega_u(\omega_u + i)\xi'(\omega_u)\right)=O(e^{-cu})                                            \\
		\phi_{BS}'(\omega_u) & = -\frac{\sigma_{BS}^2T}{2}\phi_{BS}(\omega_u)(2\omega_u + i)=o(e^{-cu})                                                                                \\
		\psi_\alpha'(u)      & = \frac{\phi'(\omega_u) - \phi'_{BS}(\omega_u)}{\omega_u(\omega_u + i)} - \psi_\alpha(u)\frac{2\omega_u + i}{\omega_u(\omega_u + i)}= O(e^{-cu}u^{-2}).
	\end{align*}
	When $\vartheta\to \pi$, the value of $\hat\lambda(\vartheta)\to\infty$.
	By \eqref{eq:h_deriv_explicit} it follows that $\lim_{\vartheta \to \pi -}h'(\vartheta)= 0$.
	One can obtain the same result when $\vartheta \to \pi$ from the right (up to changing signs in the expression for $h'$ above), thus concluding the proof of the lemma.
\end{proof}

\begin{bremark}
	Low values of the parameter $\mu$  makes $h'(\vartheta)$ tend to zero faster as $\vartheta\to\pi$.
	This improves the endpoint regularity of $h$ and can accelerate convergence of \eqref{eq:dct2} for sufficiently large $N$.
\end{bremark}

The following corollary is a standard result in Harmonic Analysis, see \cite[Section 1.6]{Katznelson2004}.

\begin{corollary}
	We have $h\in\mathcal A(\mathbb T)$.
\end{corollary}

Let $N>0$ and approximate the function $h$ with the function $h_a$ defined as
\begin{equation}
	\label{eq:dct2}
	\begin{split}
		h_a(\vartheta) & :=\sideset{}{'}\sum_{n=0}^{N-1}a_n \cos(n\vartheta)                                                        \\
		a_n            & :=\frac{2}{N}\sum_{k=0}^{N-1}\cos\left(\frac{n\pi(k + 1/2)}{N}\right)h\left(\frac{\pi(k + 1/2)}{N}\right),
	\end{split}
\end{equation}
where the single prime notation in the summation indicates that the first term is halved.

\begin{bremark}
	If we write
	\[
		h_n := h\left(\frac{\pi(n + 1/2)}{N}\right),
	\]
	then the coefficients $a_n$ can be efficiently calculated from $h_n$ using a Type II Discrete Cosine Transform (DCT-II), which requires $O(N\log N)$ floating point multiplications \cite{Strang1999DCT}.
	Modern implementations of the DCT-II transform are very efficient.
	If $N$ is not extremely large, the computational cost of calculating $a_n$ from $h_n$ is small, compared to the $N$ function evaluations of $h$.
\end{bremark}

Let $g:[-1,1]\rightarrow \mathbb C$ be defined as in \eqref{eq:change_of_variable} for the function $f=\psi_\alpha$, so that $h(\vartheta) = g(\cos\vartheta)$.
Then the approximation \eqref{eq:dct2} is strictly connected to the polynomial interpolation of $g$ on the Chebyshev points of the first kind.
More precisely, let
\[
	g_a := \sideset{}{'}\sum_{n=0}^{N-1}a_n T_n,
\]
where $T_n$ are the Chebyshev polynomials of the first kind and where $a_n$ are defined as in \eqref{eq:dct2}.
Then, for $n = 0, \dots, N-1$ we have that $g_a(x_n) = g(x_n)$ where $x_n$ are the Chebyshev nodes of the first kind
\[
	x_n = \cos\left(\frac{\pi (n + 1/2)}{N}\right).
\]
Note that this also implies that
\[
	h_a\left(\frac{\pi (n + 1/2)}{N}\right) = h\left(\frac{\pi (n + 1/2)}{N}\right).
\]

By Theorem \ref{theorem:chebyshev_fourier} we obtain the following approximation formula for the Half-Range Fourier Transform of $\psi_\alpha$
\begin{equation}
	\label{eq:heston_chebyshev}
	\begin{split}
		\int_0^\infty e^{-iux} \psi_\alpha(u) du & \approx \sideset{}{'}\sum_{n=0}^{N-1}a_n I_n(ix / c)                                              \\
		                                         & = \sideset{}{'}\sum_{n=0}^{N-1}a_n \frac{\pi}{4^{ix/c} (2ix/c + 1)B(ix/c + n + 1, ix/c - n + 1)}.
	\end{split}
\end{equation}
We remark that the coefficients $I_n(ix / c)$ can be obtained recursively from $I_0(ix/c)$ using \eqref{eq:cheby_int_recursive}, which is computationally more efficient than $N$ evaluations of the Beta function.

For $\alpha=0$, let $C_N$ denote the call option price obtained by substituting \eqref{eq:heston_chebyshev} into \eqref{eq:heston_control}.
Theorem~\ref{theorem:chebyshev_fourier}, together with $|I_0(ix/c)|\le\pi$ for real $x$, gives
\begin{equation}
	\label{eq:uniform_pricing_bound}
	\begin{aligned}
		|C(F,K,T)-C_N(F,K,T)| & \le \frac{Fe^{-rT}}{\pi}|I_0(ix/c)|\Vert h-h_a\Vert_{\mathcal A(\mathbb T)}, \\
		                      & \le Fe^{-rT}\Vert h-h_a\Vert_{\mathcal A(\mathbb T)}.
	\end{aligned}
\end{equation}
This shows that the approximation error is bounded uniformly in $K$.
Note that the same bound applies to put option prices.
The convergence rate in $N$ depends on the regularity of $h$, especially at its endpoints; exponential decay of $\psi_\alpha$ alone does not imply exponential convergence in $N$.
Furthermore, the error bound does not guarantee small relative errors for near-zero option prices.

\subsection{Practical implementation}
\label{sec:practical_implementation}

We conclude this section with a summary of the algorithm used to price European options under the Heston model via the Chebyshev method, together with some remarks on its computational cost.

Given Heston parameters, a maturity $T$ and a damping parameter $\alpha$, the algorithm proceeds as in Algorithm \ref{alg:chebyshev_heston}.

\begin{algorithm}[H]
	\caption{Chebyshev pricing of European options under the Heston model}
	\label{alg:chebyshev_heston}
	\begin{algorithmic}[1]
		\Require Heston parameters $(\kappa, \theta, \sigma, \rho, v_0)$, maturity $T$, damping parameter $\alpha$, scale factor $\mu\in(0,1]$, number of Chebyshev points $N$, grid of strikes $\{K_j\}$
		\Ensure Option prices $C(F, K_j, T)$ (or $P(F, K_j, T)$) for every strike $K_j$ in the grid
		\State Compute the Black--Scholes control volatility $\sigma_{BS}$ via \eqref{eq:bscontrol_definition}, using the stable characteristic function of Theorem \ref{theo:characteristic_stable}
		\State Compute the scale parameter $c$ via \eqref{eq:scale_mu}
		\For{$k = 0, \dots, N-1$}
		\State Compute $h_k=h(\pi(k + 1/2)/N)$, where $h$ is given by \eqref{eq:change_of_variable} \Comment{each evaluation requires one evaluation of $\psi_\alpha$}
		\EndFor
		\State Compute the coefficients $a_n$ in \eqref{eq:dct2} from $h_k$ using DCT-II
		\For{each strike $K_j$ in the grid}
		\State Evaluate $I_0(i\omega/c)$ using \eqref{eq:cheby_int}
		\State Evaluate \eqref{eq:heston_chebyshev} using the recursive formula \eqref{eq:cheby_int_recursive} for $I_n(i\omega/c)$
		\EndFor
	\end{algorithmic}
\end{algorithm}

The coefficients $a_n$ do not depend on the strike, thus they can be reused across an entire grid of strikes for fixed Heston parameters and maturity.
The cost of calculating $a_n$ is $O(N)$ for $N$ characteristic function evaluations and $O(N\log N)$ for one DCT-II transform.
Modern implementations of the DCT-II transform are highly optimized, therefore for practical purposes the cost of computing the coefficients $a_n$ is dominated by the cost of evaluating the characteristic function at $N$ point.
The evaluation of the sum \eqref{eq:heston_chebyshev} for a single strike requires $O(N)$ arithmetic operations, and relies on formula \eqref{eq:cheby_int_recursive} to avoid multiple expensive evaluations of the Beta function.

When calibrating the Heston model to market data, gradients of option prices with respect to the model parameters are required.
These can be obtained directly from the analytic gradient of the Heston characteristic function, derived in Appendix \ref{sec:gradient_derivations}, by differentiating \eqref{eq:heston_chebyshev} term by term.

\section{Numerical results}
\label{sec:numericalresults}

\subsection{Setup}
\label{sec:setup}

The prototype used for the numerical experiments in this section is written in Python.
It uses \verb|numpy| and \verb|scipy| for numerical computations and \verb|numba| for just-in-time compilation and parallel execution.
The DCT-II used by the Chebyshev method is implemented using \verb|mkl_fft|.

Calculations were performed on an Intel\textsuperscript{\textregistered} Core\textsuperscript{\texttrademark} Ultra 7 Processor 265H (16 cores, 24 MB cache, up to 5.30 GHz) laptop with 32 GB of RAM.
We use \verb|NUMBA_THREADING_LAYER=omp| and \verb|NUMBA_NUM_THREADS=8| to improve timing stability.

Table \ref{tab:testcases} lists the five Heston model parameter sets used across the section.
The parameters are chosen to cover the following cases:
\begin{itemize}
	\item short- and medium-dated options (IDs 0 and 1) from \cite{LeFloch2019Filon}
	\item long-dated FX, interest-rate and equity options (IDs 2, 3 and 4) from \cite{Andersen2007EfficientSO}.
\end{itemize}
We take $S_0=1$ and $r=0$ throughout.
The strike bounds $K_{\min}$ and $K_{\max}$ are the $1\%$ and $99\%$ quantiles, respectively, of the risk-neutral distribution of $S_T$.
They define the strike range used for the pricing tests.

\begin{table}[ht]
	\caption{Heston model parameters and strike bounds used for testing.}
	\label{tab:testcases}
	\centering
	\begin{tabular}{|Sl||Sl|Sl|Sl|Sl|Sl|Sl||Sl|Sl|}
		\hline
		ID & $\kappa$ & $\theta$ & $\sigma$ & $\rho$ & $v_0$  & $T$    & $K_{min}$ & $K_{max}$ \\ \hline
		0  & 0.254    & 0.32     & 0.344    & -0.557 & 0.826  & 0.0182 & 0.7433    & 1.3152    \\
		1  & 0.1      & 0.01     & 2.0      & 0.5    & 0.0225 & 1      & 0.6820    & 1.2649    \\
		2  & 0.5      & 0.04     & 1.0      & -0.9   & 0.04   & 10     & 0.0057    & 1.5017    \\
		3  & 0.3      & 0.04     & 0.9      & -0.5   & 0.04   & 15     & 0.0013    & 2.4987    \\
		4  & 1.0      & 0.09     & 1.0      & -0.3   & 0.09   & 5      & 0.0420    & 3.1412    \\
		\hline
	\end{tabular}
\end{table}

\subsection{Characteristic-function accuracy and the small-\texorpdfstring{$\sigma$}{sigma} limit}
\label{sec:cf_accuracy}

\begin{figure}[!t]
	\centering
	\includegraphics[width=\textwidth]{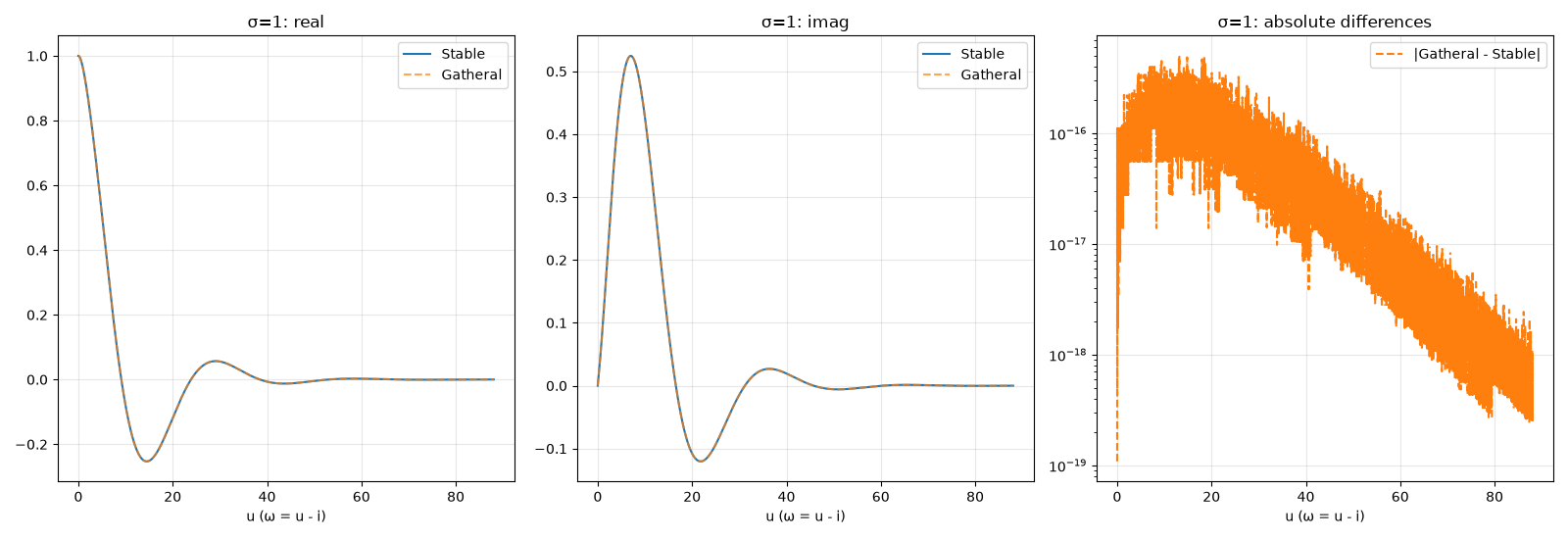}
	\includegraphics[width=\textwidth]{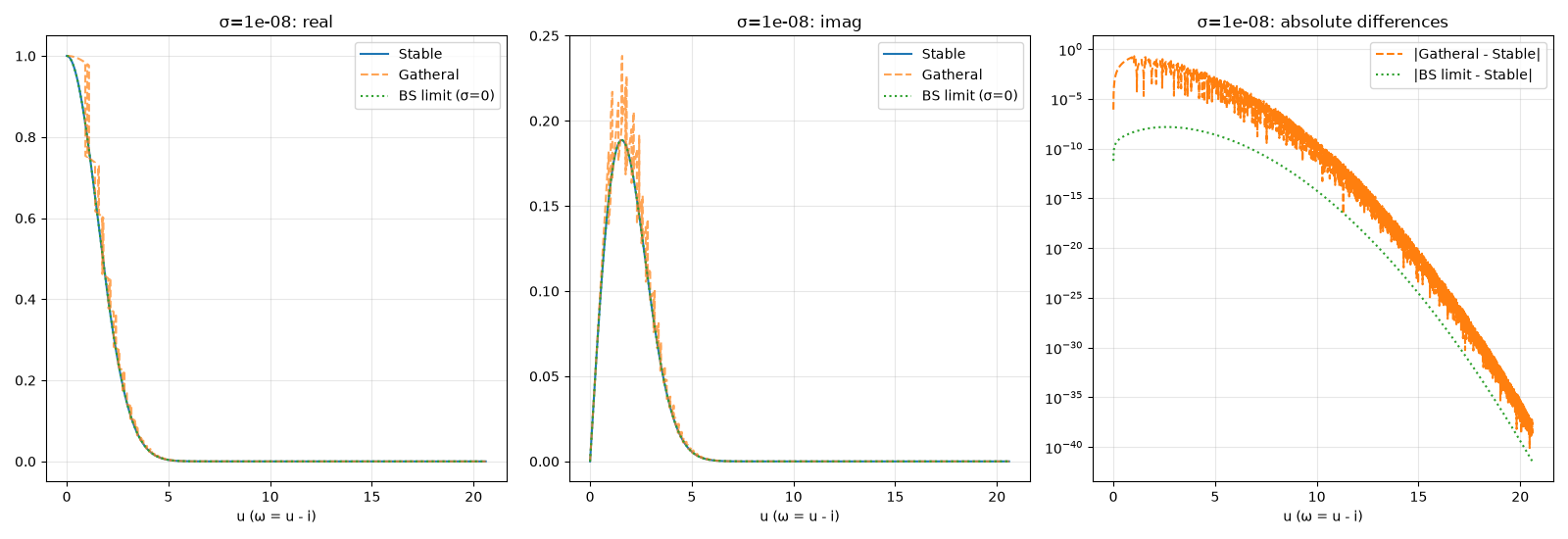}
	\caption{Characteristic functions on $\omega=u-i$ for test ID 2: $\sigma=1$ (top) and $\sigma=10^{-8}$ (bottom). The bottom panels also show the time-dependent Black--Scholes limit.}
	\label{fig:cf_accuracy}
\end{figure}

We validate the stable expression of the Heston characteristic function in Theorem \ref{theo:characteristic_stable} against Gatheral's formula \eqref{eq:gatheral}.
We use the parameters of test ID 2 in Table \ref{tab:testcases}, first with $\sigma=1$ and then with $\sigma=10^{-8}$.
The characteristic function is evaluated on the line $\omega=u-i$ for $u\in[0,-\log(10^{-4})/c]$, where $c$ is given by \eqref{eq:scale_mu} with $\mu=1$.
For $\sigma=10^{-8}$, we also compare with the time-dependent Black--Scholes limit derived in Remark \ref{remark:sigma0}.
Results are shown in Figure \ref{fig:cf_accuracy}.

For $\sigma=1$, we observe that two formulations agree up to numerical precision.
For $\sigma=10^{-8}$, we observe that the stable expression is close to the Black--Scholes limit (maximum error $1.5\times10^{-8}$), while Gatheral's expression is not (maximum error $2.1\times10^{-1}$).
Furthermore, Figure\ref{fig:cf_accuracy} shows that the stable expression is smooth and well-behaved, while Gatheral's expression is oscillatory and numerically unstable.

This analysis therefore supports convergence of the stable formulation to the deterministic-variance limit, while illustrating the cancellation in the standard Gatheral's formula.

\subsection{Pricing accuracy and computational cost}

In this section we analyse the numerical performance of the Chebyshev method introduced in Section \ref{sec:hestonchebyshev}.
This method is compared against a series of other numerical methods.
\begin{enumerate}[leftmargin=*]
	\item \textbf{Gaussian quadrature}.
	      We consider Chebyshev--Gauss quadrature with $\mu = 0.5$.
	      See appendix \ref{sec:quadrature_methods} for a detailed overview of quadrature methods.
	\item \textbf{COS}.
	      We consider both the standard COS method \cite{FangOosterlee2009COS}, and the alternative method presented in \ref{sub:alternative_formula_for_call_option_prices}, denoted as $\textrm{COS}_{\alpha=0}$.
	      The following truncation range is used
	      \[
		      [a, b] = \left[c_1 - L \sqrt{c_2}, c_1 + L \sqrt{c_2}\right],
	      \]
	      where $c_n$ is the $n$-th cumulant of $\log(S_T/ F_{T, 0})$ and $L\in\{6,12,24\}$.
	      We employ the Black--Scholes control variate technique from Section \ref{sec:control_variate} to improve convergence.
	\item \textbf{Filon quadrature}.
	      We consider Flinn's improvement to Filon's quadrature, and use the adaptive Simpson \verb|modsim| algorithm for selecting the quadrature points  \cite{LeFloch2019Filon}.
	      Again, a Black--Scholes control variate technique is employed to improve convergence.
\end{enumerate}
For all methods, calculations which are not strike-dependent (e.g., calls to the characteristic function) are cached to allow faster computation on a grid of multiple strikes, see \cite{Kilin2011AcceleratingTC}.
Except for the standard COS method, we always set the damping parameter $\alpha=0.0$ to reduce numerical instabilities for very ITM or OTM options.

For all combinations of methods and parameters, call option prices are estimated on a dense grid of $10{\scriptstyle,}000$ log-equispaced strikes in the interval $[K_{min}, K_{max}]$, and the maximum absolute error with respect to reference prices is reported.
Reference prices are computed using Chebyshev--Gauss quadrature with $N = 1{\scriptstyle,}000{\scriptstyle,}000$ and $\mu=0.5$.
In Table \ref{tab:benchmarking_analysis} we report the maximum error for each method, test case and number of evaluation points $N$\footnote{For the Filon method, we iteratively search for a tolerance level which results in the closest number of evaluation point to $N$.}.
Two variations of the Chebyshev method are considered for $\mu = 1$ and $\mu = 0.5$.
The COS columns are grouped by truncation parameter $L$ and damping parameter $\alpha$ to include all six variants.
Differences near machine precision should not be interpreted as meaningful accuracy rankings.

\begin{table}[!ht]
	\caption{Maximum absolute pricing errors. The smallest displayed errors in each row are highlighted.}
	\label{tab:benchmarking_analysis}
	\centering
	\footnotesize
	\setlength{\tabcolsep}{1.4pt}
	\begin{tabular}{|Sl|Sl||Sc|Sc||Sc|Sc|Sc|Sc|Sc|Sc||Sc|Sc|}
		\hline
		\multirow{3}{*}{ID} & \multirow{3}{*}{$N$} & \multicolumn{2}{c||}{Chebyshev}          & \multicolumn{6}{c||}{COS}                & \multirow{3}{*}{Filon}     & \multirow{3}{*}{Quad.}                                                                                                                                                                                              \\
		\cline{3-10}
		                    &                      & \multirow{2}{*}{$\mu=1$}                 & \multirow{2}{*}{$\mu=0.5$}               & \multicolumn{2}{c|}{$L=6$} & \multicolumn{2}{c|}{$L=12$} & \multicolumn{2}{c||}{$L=24$} &                                          &                                                                                                             \\
		\cline{5-10}
		                    &                      &                                          &                                          & $\alpha=-1$                & $\alpha=0$                  & $\alpha=-1$                  & $\alpha=0$                               & $\alpha=-1$ & $\alpha=0$                               &         &                                          \\
		\hline
		0                   & 32                   & 2.6e-11                                  & 2.6e-11                                  & 1.7e-06                    & 2.5e-06                     & 7.3e-08                      & 6.4e-08                                  & 3.7e-05     & 3.4e-05                                  & 6.8e-09 & \cellcolor[HTML]{D9D9D9}\textbf{7.1e-12} \\
		1                   & 32                   & \cellcolor[HTML]{D9D9D9}\textbf{8.2e-06} & 1.0e-04                                  & 3.2e-03                    & 8.1e-03                     & 4.6e-03                      & 5.7e-03                                  & 1.3e-02     & 1.3e-02                                  & 1.1e-04 & 4.0e-04                                  \\
		2                   & 32                   & 5.8e-06                                  & \cellcolor[HTML]{D9D9D9}\textbf{2.1e-07} & 1.1e-02                    & 1.1e-02                     & 3.7e-02                      & 3.4e-02                                  & 8.6e-02     & 5.5e-02                                  & 1.6e-06 & 1.6e-02                                  \\
		3                   & 32                   & 8.3e-07                                  & \cellcolor[HTML]{D9D9D9}\textbf{2.6e-08} & 1.0e-02                    & 7.6e-03                     & 4.5e-02                      & 2.9e-02                                  & 8.5e-02     & 4.6e-02                                  & 4.9e-07 & 5.6e-03                                  \\
		4                   & 32                   & 3.8e-07                                  & \cellcolor[HTML]{D9D9D9}\textbf{4.0e-09} & 7.4e-04                    & 2.3e-04                     & 3.0e-03                      & 1.9e-03                                  & 2.4e-02     & 1.3e-02                                  & 5.5e-07 & 2.3e-05                                  \\
		\hline
		0                   & 64                   & 2.7e-14                                  & 2.7e-14                                  & 1.7e-06                    & 2.5e-06                     & 3.1e-16                      & \cellcolor[HTML]{D9D9D9}\textbf{5.6e-17} & 6.4e-08     & 5.7e-08                                  & 5.8e-11 & 3.4e-15                                  \\
		1                   & 64                   & \cellcolor[HTML]{D9D9D9}\textbf{6.3e-08} & 7.1e-07                                  & 2.9e-03                    & 7.9e-03                     & 1.1e-03                      & 3.9e-03                                  & 4.7e-03     & 4.3e-03                                  & 1.8e-07 & 1.7e-05                                  \\
		2                   & 64                   & 9.9e-07                                  & \cellcolor[HTML]{D9D9D9}\textbf{7.4e-09} & 3.3e-03                    & 1.9e-03                     & 1.0e-02                      & 1.1e-02                                  & 3.7e-02     & 3.4e-02                                  & 2.3e-08 & 1.1e-03                                  \\
		3                   & 64                   & 1.5e-07                                  & \cellcolor[HTML]{D9D9D9}\textbf{3.1e-10} & 3.6e-03                    & 8.4e-04                     & 8.6e-03                      & 7.6e-03                                  & 4.5e-02     & 2.8e-02                                  & 1.5e-07 & 2.6e-04                                  \\
		4                   & 64                   & 5.2e-08                                  & \cellcolor[HTML]{D9D9D9}\textbf{1.8e-10} & 8.0e-04                    & 2.3e-04                     & 6.5e-05                      & 4.2e-05                                  & 3.0e-03     & 1.9e-03                                  & 1.5e-09 & 7.6e-07                                  \\
		\hline
		0                   & 128                  & 4.2e-16                                  & 4.2e-16                                  & 1.7e-06                    & 2.5e-06                     & 3.1e-16                      & \cellcolor[HTML]{D9D9D9}\textbf{5.6e-17} & 3.1e-16     & \cellcolor[HTML]{D9D9D9}\textbf{5.6e-17} & 7.5e-14 & \cellcolor[HTML]{D9D9D9}\textbf{5.6e-17} \\
		1                   & 128                  & \cellcolor[HTML]{D9D9D9}\textbf{1.4e-09} & 4.1e-09                                  & 2.9e-03                    & 7.9e-03                     & 4.2e-04                      & 3.9e-03                                  & 1.3e-03     & 1.3e-03                                  & 4.2e-09 & 5.4e-07                                  \\
		2                   & 128                  & 1.8e-07                                  & \cellcolor[HTML]{D9D9D9}\textbf{3.0e-10} & 1.6e-03                    & 1.3e-04                     & 1.8e-03                      & 1.9e-03                                  & 1.0e-02     & 1.1e-02                                  & 9.6e-10 & 3.5e-05                                  \\
		3                   & 128                  & 2.9e-08                                  & \cellcolor[HTML]{D9D9D9}\textbf{6.8e-12} & 3.0e-03                    & 2.4e-05                     & 9.2e-04                      & 8.2e-04                                  & 8.4e-03     & 7.6e-03                                  & 2.9e-10 & 7.5e-06                                  \\
		4                   & 128                  & 7.3e-09                                  & \cellcolor[HTML]{D9D9D9}\textbf{8.2e-12} & 8.0e-04                    & 2.3e-04                     & 5.0e-07                      & 5.3e-08                                  & 6.1e-05     & 4.1e-05                                  & 1.2e-10 & 3.1e-08                                  \\
		\hline
		0                   & 256                  & 5.6e-17                                  & 5.6e-17                                  & 1.7e-06                    & 2.5e-06                     & 3.1e-16                      & 5.6e-17                                  & 3.1e-16     & \cellcolor[HTML]{D9D9D9}\textbf{2.8e-17} & 1.0e-15 & 5.6e-17                                  \\
		1                   & 256                  & 2.2e-10                                  & \cellcolor[HTML]{D9D9D9}\textbf{5.1e-11} & 2.9e-03                    & 7.9e-03                     & 4.1e-04                      & 3.9e-03                                  & 2.5e-04     & 6.3e-04                                  & 2.5e-10 & 1.7e-08                                  \\
		2                   & 256                  & 3.3e-08                                  & \cellcolor[HTML]{D9D9D9}\textbf{1.3e-11} & 1.7e-03                    & 1.8e-06                     & 1.8e-04                      & 1.3e-04                                  & 1.8e-03     & 1.9e-03                                  & 2.9e-10 & 1.1e-06                                  \\
		3                   & 256                  & 5.7e-09                                  & \cellcolor[HTML]{D9D9D9}\textbf{3.1e-13} & 3.0e-03                    & 3.5e-06                     & 1.4e-04                      & 2.3e-05                                  & 8.4e-04     & 8.1e-04                                  & 2.5e-10 & 2.4e-07                                  \\
		4                   & 256                  & 1.1e-09                                  & \cellcolor[HTML]{D9D9D9}\textbf{3.9e-13} & 8.0e-04                    & 2.3e-04                     & 4.2e-07                      & 5.5e-10                                  & 7.4e-08     & 5.3e-08                                  & 1.6e-11 & 1.3e-09                                  \\
		\hline
		0                   & 512                  & \cellcolor[HTML]{D9D9D9}\textbf{2.8e-17} & \cellcolor[HTML]{D9D9D9}\textbf{2.8e-17} & 1.7e-06                    & 2.5e-06                     & 3.1e-16                      & 5.6e-17                                  & 3.1e-16     & \cellcolor[HTML]{D9D9D9}\textbf{2.8e-17} & 5.6e-17 & 5.6e-17                                  \\
		1                   & 512                  & 4.4e-11                                  & \cellcolor[HTML]{D9D9D9}\textbf{7.9e-13} & 2.9e-03                    & 7.9e-03                     & 4.1e-04                      & 3.9e-03                                  & 2.4e-05     & 5.8e-04                                  & 2.4e-10 & 6.5e-10                                  \\
		2                   & 512                  & 6.4e-09                                  & \cellcolor[HTML]{D9D9D9}\textbf{6.0e-13} & 1.7e-03                    & 2.3e-07                     & 5.4e-05                      & 1.8e-06                                  & 1.3e-04     & 1.3e-04                                  & 2.8e-10 & 3.8e-08                                  \\
		3                   & 512                  & 1.1e-09                                  & \cellcolor[HTML]{D9D9D9}\textbf{1.6e-14} & 3.0e-03                    & 3.5e-06                     & 1.4e-04                      & 5.5e-08                                  & 2.4e-05     & 2.3e-05                                  & 2.5e-10 & 8.8e-09                                  \\
		4                   & 512                  & 1.6e-10                                  & \cellcolor[HTML]{D9D9D9}\textbf{1.9e-14} & 8.0e-04                    & 2.3e-04                     & 4.2e-07                      & 5.5e-10                                  & 5.2e-13     & 3.1e-13                                  & 1.6e-11 & 5.5e-11                                  \\
		\hline
		0                   & 1024                 & \cellcolor[HTML]{D9D9D9}\textbf{2.8e-17} & \cellcolor[HTML]{D9D9D9}\textbf{2.8e-17} & 1.7e-06                    & 2.5e-06                     & 3.1e-16                      & 5.6e-17                                  & 3.1e-16     & \cellcolor[HTML]{D9D9D9}\textbf{2.8e-17} & 5.6e-17 & \cellcolor[HTML]{D9D9D9}\textbf{2.8e-17} \\
		1                   & 1024                 & 8.9e-12                                  & \cellcolor[HTML]{D9D9D9}\textbf{1.5e-14} & 2.9e-03                    & 7.9e-03                     & 4.1e-04                      & 3.9e-03                                  & 5.9e-06     & 5.8e-04                                  & 2.4e-10 & 2.6e-11                                  \\
		2                   & 1024                 & 1.3e-09                                  & \cellcolor[HTML]{D9D9D9}\textbf{2.9e-14} & 1.7e-03                    & 2.3e-07                     & 5.5e-05                      & 9.5e-10                                  & 1.8e-06     & 1.7e-06                                  & 2.8e-10 & 1.4e-09                                  \\
		3                   & 1024                 & 2.3e-10                                  & \cellcolor[HTML]{D9D9D9}\textbf{1.3e-15} & 3.0e-03                    & 3.5e-06                     & 1.4e-04                      & 1.1e-12                                  & 4.9e-07     & 5.5e-08                                  & 2.5e-10 & 3.5e-10                                  \\
		4                   & 1024                 & 2.5e-11                                  & 1.1e-15                                  & 8.0e-04                    & 2.3e-04                     & 4.2e-07                      & 5.5e-10                                  & 1.3e-13     & \cellcolor[HTML]{D9D9D9}\textbf{3.1e-16} & 1.6e-11 & 2.7e-12                                  \\
		\hline
	\end{tabular}
\end{table}

\begin{figure}[!ht]
	\centering
	\captionsetup{skip=3pt}
	\includegraphics[width=0.9\linewidth]{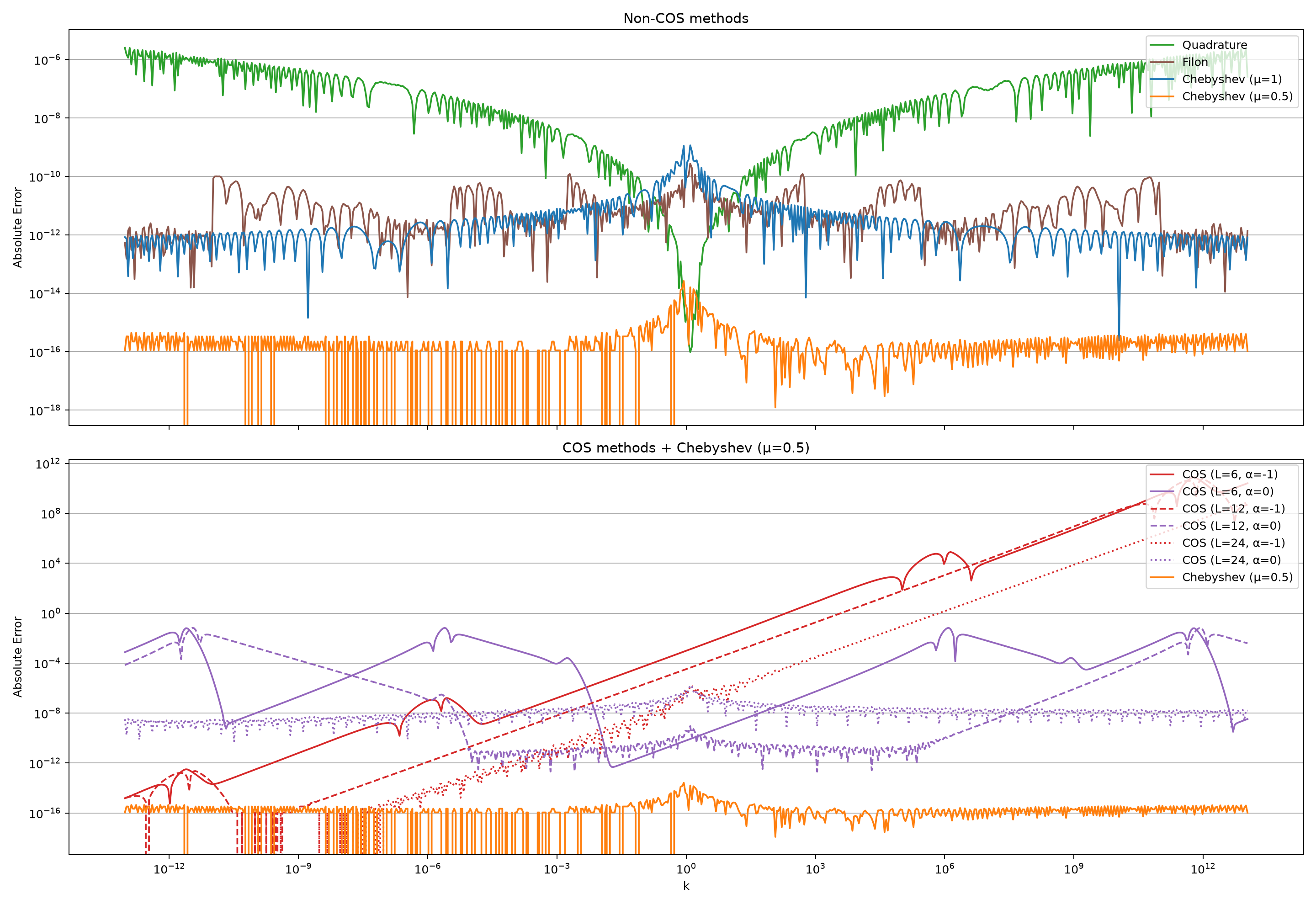}
	\caption{Absolute errors for an extremely wide strike range (ID 2, $N=1{\scriptstyle,}024$).}
	\label{fig:error_wrt_strike}

	\medskip
	\includegraphics[width=0.9\linewidth]{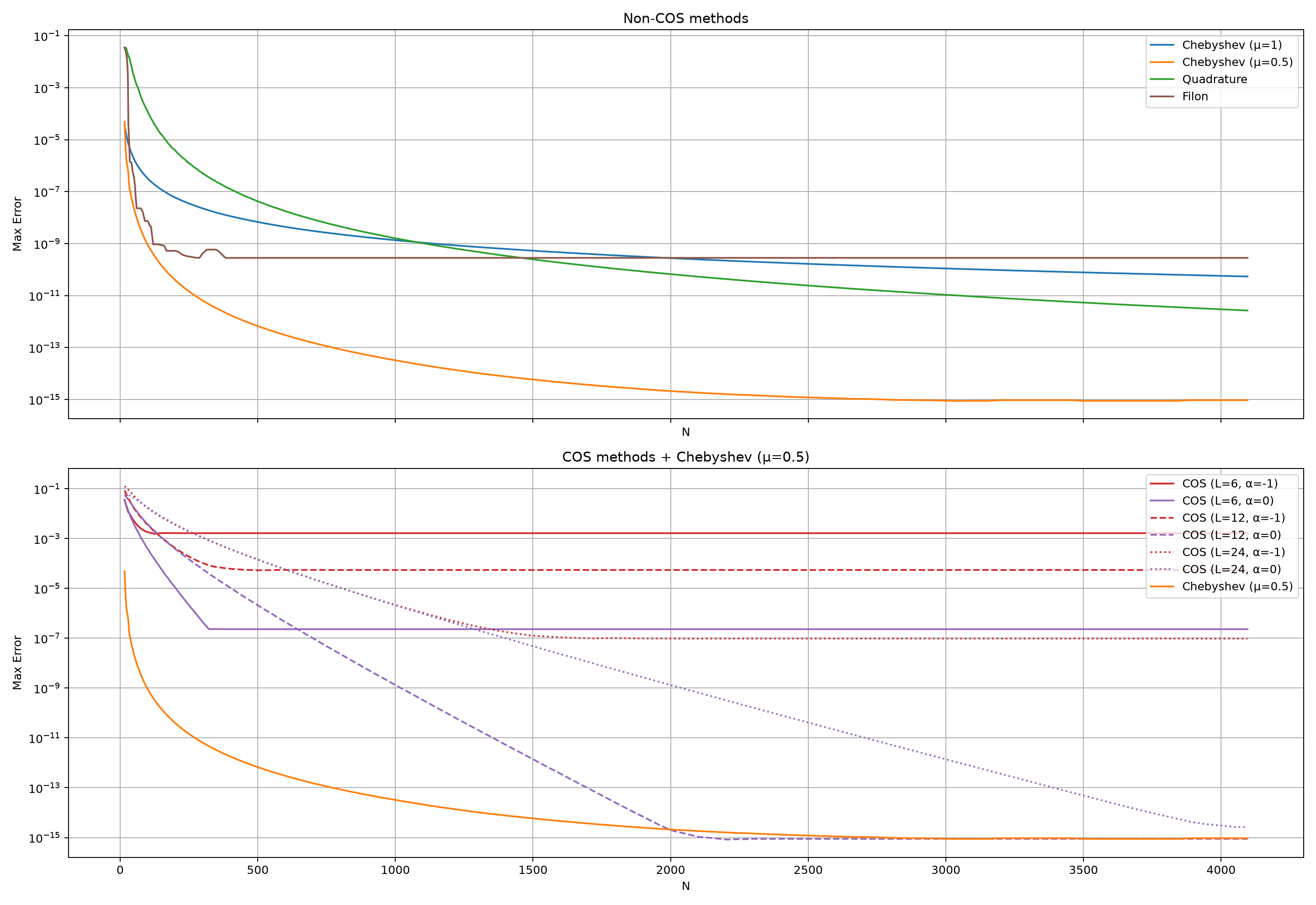}
	\caption{Maximum absolute error versus number of evaluation points $N$ (ID 2). Strike range as in Table \ref{tab:testcases}.}
	\label{fig:benchmarking_analysis}
\end{figure}

In Figure \ref{fig:error_wrt_strike} we report the absolute error as a function of the strike price for test ID 2 and $N=1{\scriptstyle,}024$.
A very wide strike range is considered to show the performance of the methods for extremely ITM and OTM call options.

\begin{figure}[!ht]
	\centering
	\captionsetup{skip=3pt}
	\includegraphics[width=0.9\linewidth]{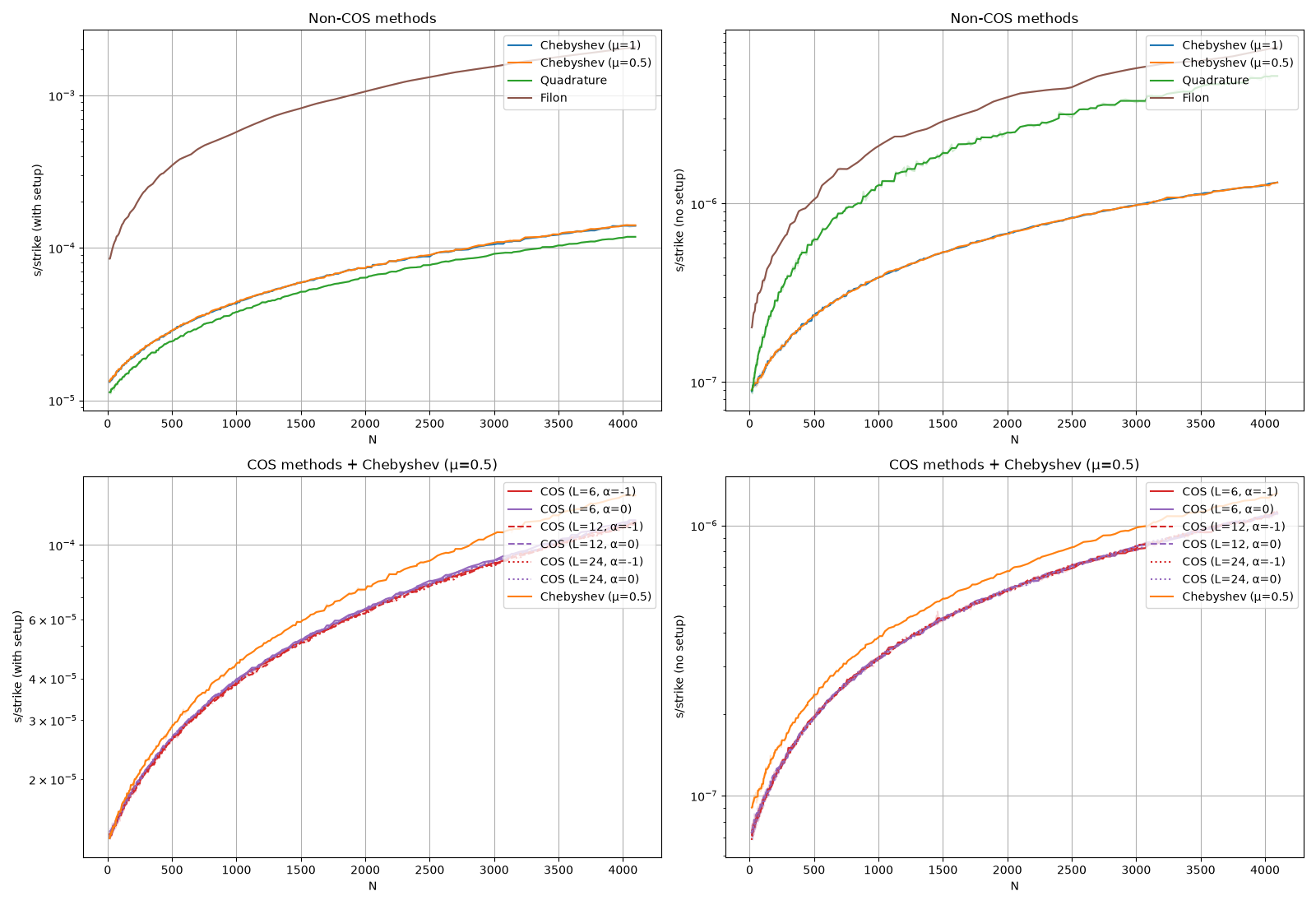}
	\caption{Runtime versus number of evaluation points $N$ (ID 2). Single strike with setup (left), average of 100 strikes without setup (right).}
	\label{fig:benchmarking_time}

	\medskip
	\includegraphics[width=0.9\linewidth]{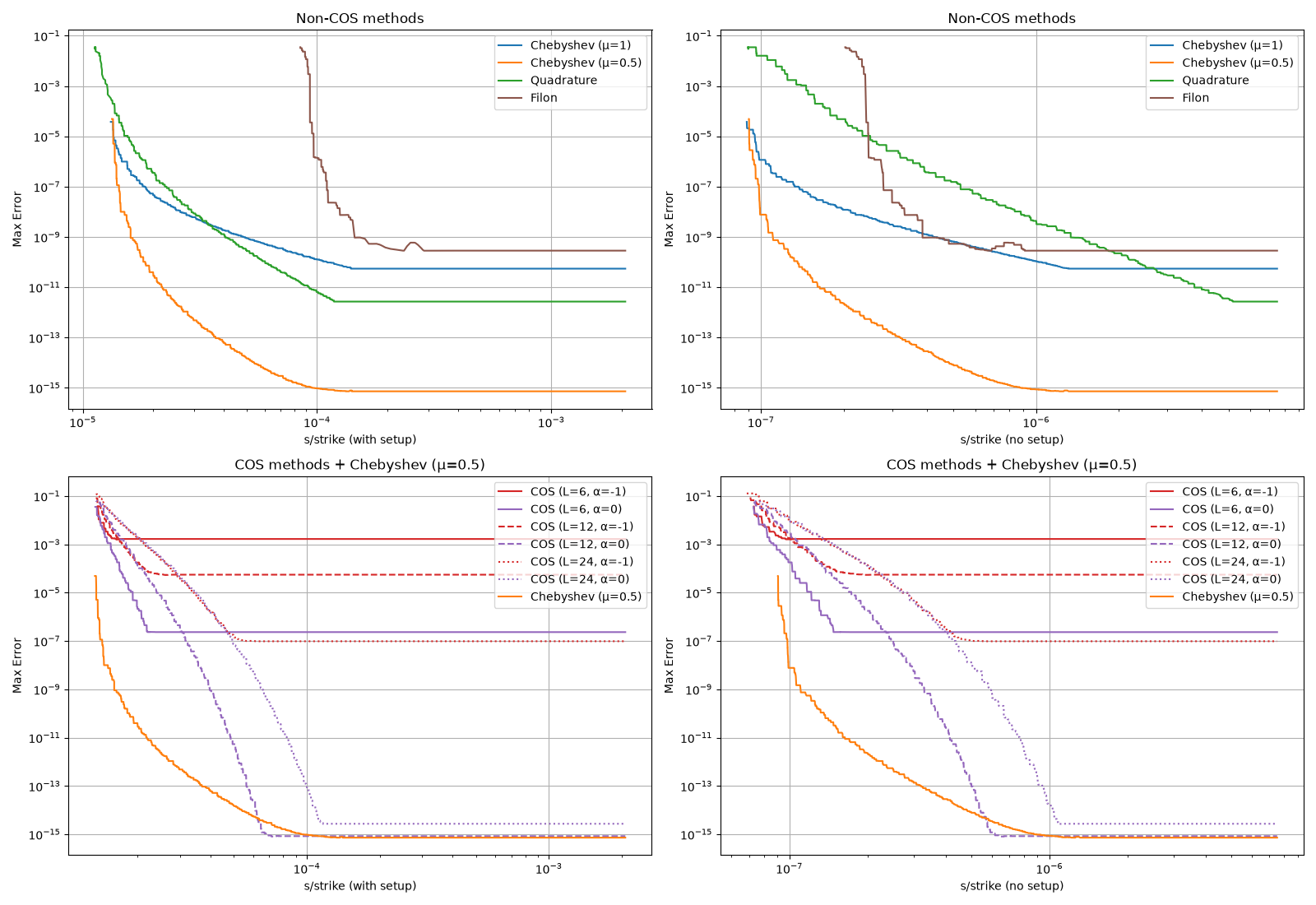}
	\caption{Accuracy--runtime trade-off (ID 2). Single strike with setup (left), average of 100 strikes without setup (right).}
	\label{fig:benchmarking_time_error}
\end{figure}

Figures \ref{fig:benchmarking_analysis}--\ref{fig:benchmarking_time_error} separately report accuracy, runtime, and the accuracy--runtime trade-off for test ID 2 and various values of $N$.
Accuracy is measured as the maximum absolute error on the dense $10{\scriptstyle,}000$-strike grid.
Two runtime measurements are reported: time for a single strike including setup\footnote{Setup refers to all calculations that are cached when evaluating multiple strikes, such as the DCT-II coefficient calculation, or the adaptive algorithm of Filon Quadrature.}, and average time per strike across 100 strikes excluding setup.
The first measurement is relevant to capture the setup cost of the methods, while the second is relevant for applications where multiple strikes are evaluated.
Execution times are the fastest of 100 runs, each averaging 200 iterations, with an untimed warmup before each run.
The accuracy--runtime trade-off is reported using smoothed runtimes to reduce noise from the measurements.

Our analysis shows the following:
\begin{itemize}
	\item The Chebyshev method is particularly effective in the medium- and long-dated cases. Although quadrature and COS methods can be more accurate for cetain configurations, Chebyshev generally achieves high accuracy.
	\item Execution times for Chebyshev, COS and Quadrature methods (as a function of evaluation points) are comparable. On the other hand, the Filon method is significantly slower, due to the adaptive selection of evaluation points.
	\item The Chebyshev and Filon methods are stable across the entire strike range. Other methods show significant errors for very ITM or OTM strikes.
	\item COS convergence depends on both $L$ and $N$: widening the truncation interval requires more terms to resolve the series. In test ID 2, $\textrm{COS}_{\alpha=0}$ reaches substantially smaller errors than standard COS. This advantage does not hold for every parameter set (e.g., ID 1).
\end{itemize}

\clearpage

\section{Conclusion}
\label{sec:conclusion}

In this paper we introduced the Chebyshev method, a new technique for evaluating the Half-Range Fourier Transform of a complex-valued function with exponential decay, and we applied it to the pricing of European options under the Heston model.
Together with the method itself, we derived an alternative expression for the Heston characteristic function that remains numerically stable as $\sigma\to 0$, and that allows for a direct computation of the Black--Scholes control volatility used to stabilise the pricing integrand.

The method guarantees a uniform bound on pricing errors, as shown by \eqref{eq:uniform_pricing_bound} when the damping parameter $\alpha=0$.
This is confirmed by our numerical experiments, which show that the method is robust across a wide range of strikes, including extremely in-the-money and out-of-the-money option.
Other established methods, such as quadrature and COS methods, are known to be lose accuracy in those extreme cases.
The Chebsyhev method uses uniformly spaced evaluation points, so it is simple to implement, and its performance is competitive with quadrature and COS methods when using a limited number of characteristic function evaluations.

A limitation of the method, inherited from Proposition \ref{prop:limit_infty}, is that its applicability relies on the exponential decay of the pricing integrand, which requires $|\rho|<1$.
The case $\rho=\pm 1$ is analysed in Appendix \ref{sec:asymptotic_decay}, and it is shown to have a sub-exponential decay rate.
Additionally, the method as presented is tailored to models, such as Heston, for which the characteristic function is known in closed form.

Extending the Chebyshev method to other affine or stochastic volatility models with a known characteristic function, and to other option payoffs, is a natural direction for future work.
Combining the method with the analytic gradients of Appendix \ref{sec:gradient_derivations} to accelerate model calibration to market data is another promising application.

\appendix

\section{Stable characteristic function -- Regularity}

In this section we derive regularity results for the Heston characteristic function formulation presented in~\ref{sec:characteristic}.

\begin{proposition}
	\label{prop:non_zero}
	Assume that either $\Re(\omega) > 0$ or that $\omega\in i[-1, 0]$.
	Then
	\[
		G_2:=1 + \frac{(c-d)h}{2} \not\in \mathbb R^-_0.
	\]
\end{proposition}
\begin{proof}
	Write $\omega = u-i(\alpha + 1)$.
	\footnote{This is consistent with what is done, for instance, in \cite{Albrecher2006TheLH}.}
	The quantity $c$ seen as a function of $\omega$ is an entire function.
	If $u >0$, the quantity $d$ is also holomorphic with respect to $\omega$, which implies that $G_2$ is holomorphic on the right-half plane.
	This is because
	\begin{equation}
		\label{eq:dsquared}
		d=\sqrt{(1-\rho^2)\sigma^2\omega^2 + i(\sigma^2-2\rho\sigma\kappa)\omega + \kappa^2}.
	\end{equation}
	Thus, $d^2 \in \mathbb R^-_0$ implies that $\omega$ is purely imaginary and therefore that $u=0$.
	As shown in \cite{Albrecher2006TheLH}, if $u>0$ we have $G_2 \not\in \mathbb R^-.$
	By the open mapping theorem, we conclude that $G_2\neq 0$ for $u>0$.

	If instead $u=0$ and $-1\le \alpha \le 0$, we have that
	\begin{align*}
		c & = \kappa - \rho\sigma (\alpha + 1)                                      \\
		d & = \sqrt{(\kappa - \rho\sigma (\alpha + 1))^2-\alpha(\alpha+1)\sigma^2}.
	\end{align*}
	We observe that $d\ge 0$ and that $-d \le c\le d$, which implies that
	\[
		0<e^{-dT} \le G_2\le 1.
	\]
\end{proof}

\begin{proposition}
	\label{prop:holo_extend}
	There exist numbers $a_- < -1$ and $a_+ > 0$ such that the function $\log\phi$ given by \eqref{eq:gatheral} can be extended holomorphically to the open domain $\mathbb C \setminus i((-\infty, a_-] \cup [a_+, \infty))$.
	Furthermore, $\log\phi(0) = \log\phi(-i) = 0$.
\end{proposition}
\begin{proof}
	One can verify that, for each point where \eqref{eq:gatheral} is well-defined, the expression can be written as
	\begin{align*}
		\log\phi(\omega) & = \frac{\kappa\theta}{\sigma^2}\left((c - d)T - 2\log\left( 1 + \frac{(c-d)h}{2} \right)\right)-v_0\frac{h}{2 + (c-d)h} \omega(i + \omega) \\
		                 & =\omega(i + \omega)\left(\kappa\theta \int_0^Tf(\omega, t) dt - v_0 f(\omega, T)\right),
	\end{align*}
	where, for each $0\le t \le T$, we write $h_t = (1 - e^{-dt})/d$ and define
	\begin{align*}
		f(\omega, t) : & = \frac{h_t}{2 + (c-d)h_t}                             \\
		               & =\frac{\sinh(dt/2) / d}{\cosh(dt/2) + c\sinh(dt/2)/d}.
	\end{align*}
	Note that the expression above was also derived in \cite{BanoRollin2010DensityLogSpot}.
	The series expansions at $0$ of the entire functions $\cosh(z)$ and $\sinh(z)/z$ only have even terms, which implies that $\cosh(\sqrt{z})$ and $\sinh(\sqrt{z})/\sqrt{z}$ are entire functions.
	It follows that $f(\omega, t)$ is a meromorphic function on $\mathbb C$ for all $0\le t\le T$.
	Additionally, one can show that the roots of the numerator of $f(\omega, t)$ are disjoint from the roots of the denominator, showing that each root of the function $f_{den}(\omega, t) = \cosh(dt/2) + c\sinh(dt/2)/d$ is a pole of $f(\omega, t)$.
	Note that, since $f_{den}$ is smooth with respect to $t$, by Rouche's theorem, singularities of $f$ move continuously with respect to $t$.

	As shown in \cite[Proposition 5.4]{BanoRollin2010DensityLogSpot}, singularities of $f$ lie on the imaginary axis\footnote{One needs to set $z=-i\omega$ in \cite{BanoRollin2010DensityLogSpot}, as in that paper they work with the moment generating function, instead of the characteristic function.}.
	This is also a consequence of \cite[Theorem 2.1]{Lucic2015SingHeston}.
	By Proposition \ref{prop:non_zero}, these zeros cannot lie in the closed segment $i[-1, 0]$.

	Finally, assume that $\omega \in \mathbb C\setminus i((-\infty, -1)\cup(0, \infty))$.
	For each $t\in [0, T]$ we have that $f(\omega, t)$ is holomorphic and bounded in a neighbourhood of $\omega$.
	Since $f(\omega, t)$ is a smooth function in the variables $\omega$ and $t$, and since $[0, T]$ is compact, there exists $M>0$ and $U\ni \omega$ so that, for every $t\in [0, T]$ the function $f(\omega, t)$ is holomorphic in $U$ and $|f(\omega, t)|\le M$ on the same set.
	Given any closed path $\gamma\subset U$, by Fubini's Theorem and Cauchy's Theorem it follows that
	\[
		\oint_\gamma\int_0^Tf(\omega, t) dt dz = \int_0^T \oint_\gamma f(\omega, t) dz dt = 0.
	\]
	This implies that $\log\phi$ can be holomorphically extended to $U$, thus proving the result.
	The fact that $\log\phi(0)=\log\phi(-i) = 0$ is also a trivial consequence.
\end{proof}

Recall that the \emph{strip of regularity} of the Heston model is the largest set in $\mathbb C$ of the form $S_X=\{z\in\mathbb C: a^*_- < \Im z < a^*_+\}$, for some $a^*_- < 0 < a^*_+$, such that the function $\phi$ exists and is holomorphic in $S_X$.
Such strip exists thanks to \cite[Theorem 7.1.1]{Luckacs1970Characteristic}.
The maximal values $a_\pm$ for which Proposition \ref{prop:holo_extend} holds true must satisfy $a^*_- \leq a_-$ and $a^*_+ \geq a_+$.
This proves Corollary \ref{cor:strip_regularity}, stated in Section \ref{sec:characteristic}.

We conclude this section with a result describing the behaviour of the term $\kappa/(c+d)$ which appears in Theorem \ref{theo:characteristic_stable}.
Indeed, Proposition \ref{prop:bound_kappa} implies that, as long as $\omega=u - (\alpha + 1) i$ is bounded away from $-i$, the term $\kappa/(c + d)$ is bounded by a constant.

\begin{proposition}
	\label{prop:bound_kappa}
	Assume that $\omega=u-(\alpha + 1) i$ with $u>0$ and $-1\le \alpha \le 0$.
	Then
	\[
		\left|\frac{\kappa}{c+d}\right|\le \sqrt{2} \max\left(1,\frac{1}{u - \alpha}\right).
	\]
\end{proposition}

Before proving Proposition \ref{prop:bound_kappa}, we need the following lemma.

\begin{lemma}
	\label{lem:monotonically_increasing_root}
	Let $a, c\ge 0$, $b\in \mathbb R$ and $z\in \mathbb C$ with $\Re(z)>0$.
	Then
	\[
		g(z)=\Re\left(\frac{2az + ib}{2\sqrt{az^2 + ibz + c}}\right) \ge 0.
	\]
\end{lemma}
\begin{proof}
	Note that $g(z)=\Re(f'(z))$ where
	\[
		f(z) = \sqrt{a z^2 + ibz + c}.
	\]
	Note that if $\Re(z)>0$ the function $f$ is holomorphic and well-defined since $a z^2 + ibz + c \in \mathbb R^-_0$ implies that $z\in i\mathbb R$.
	If $z=x+iy$, then we have that
	\begin{align*}
		\Re(f) & = \Re\left(\sqrt{(ax^2 - ay^2 - by + c) + ix (b + 2ay)}\right)                                            \\
		       & =\sqrt{\frac{1}{2}\left(\sqrt{(ax^2 - ay^2 - by + c)^2 + x^2 (b + 2ay)^2} + (ax^2 - ay^2 - by +c)\right)} \\
		       & =\sqrt{\frac{1}{2}\left(\sqrt{a^2x^4 + ((b + ay)^2 + a^2 y^2 + 2ac)x^2 + C_1} + ax^2 + C_2\right)},
	\end{align*}
	where $C_{1,2}$ are two real constants.
	It is immediate to see that $\Re(f)$ is the square root of the sum of two functions that are monotonically increasing in $x$, and therefore that $\Re(f)$ is also monotonically increasing in $x$.
	Since $f$ is holomorphic, it follows that
	\[
		0\le \partial_x \Re(f) = \Re(f'(z)) = g(z).
	\]
\end{proof}

\begin{proof}[Proof of Proposition \ref{prop:bound_kappa}]
	Note that $c+d=0$ implies that $0=c^2-d^2=\omega(\omega + i) \sigma^2$, which is not possible thanks to the assumptions of the Proposition.
	It follows that the case $\kappa=0$ is trivially true.
	Note that it is sufficient to prove the proposition under the assumption that $\kappa=1$.
	We obtain all cases $\kappa > 0$ by writing $\sigma'=\sigma\kappa$ so that
	\[
		\frac{c+d}{\kappa} = 1 - i\omega\rho\sigma' + \sqrt{(1 - i\omega\rho\sigma')^2 +\omega(\omega + i)(\sigma')^2}.
	\]


	Note that
	\begin{align*}
		\sqrt{2}|c+d|=|(c+d)(1 + i)|\ge \Re((c + d) (1 + i)).
	\end{align*}
	Furthermore, when $\rho < 0$, it is not hard to show that $\Re(c)\ge 1$ and $\Re(d)\ge \sqrt{\Re(d^2)}\ge 1$, which implies that $|c+d|\ge 2$.
	Therefore, the proposition is a consequence of the following claim.
	\begin{claim}
		Assume that $\kappa=1$ and $\rho\ge 0$, then the following inequality holds
		\begin{equation}
			\label{eq:claim_norm}
			\Re((c + d) (1 + i)) \ge \min(1, u-\alpha).
		\end{equation}
	\end{claim}

	Fix $r\ge 0$ and let $u = r + \alpha$.
	We aim to find the value of $\alpha \in [\max(-1, -r), 0]$ which minimizes the left-hand side of \eqref{eq:claim_norm}, while keeping the right-hand side constant.
	As shown in the proof of Proposition \ref{prop:non_zero}, the quantities $c$ and $d$ are holomorphic functions of $\omega$.
	We write $c_\omega$ and $d_\omega$ for the complex derivatives of these two functions.

	As long as $u>0$ it follows that
	\begin{align*}
		\partial_\alpha \Re((c + d) (1 + i)) & = 2\Re(c_\omega + d_\omega)    \\
		                                     & =2\Re(-i\rho\sigma + d_\omega) \\
		                                     & =2\Re(d_\omega)                \\
		                                     & \ge 0.
	\end{align*}
	Where the last inequality is a consequence of Lemma \ref{lem:monotonically_increasing_root} and equation \eqref{eq:dsquared}.
	One can show that
	\[
		\Re(d^2) = (1-\rho^2)\sigma^2 u^2 + (1-\rho\sigma(\alpha + 1))^2 - \sigma^2\alpha(\alpha + 1),
	\]
	which is non-negative under the assumptions of the proposition.
	This implies the limit of $d$ for $u\to 0$ is always well-defined\footnote{If $\alpha<-1$ or $\alpha >0$, $d^2$ may converge to the negative real line for $u\to 0$, thus leading to discontinuity of $d$ at $u=0$. Such discontinuity could be removed by choosing an adequate branch of the square root.}.
	We conclude that the value of $\Re((c + d) (1 + i))$ is minimal for $\alpha = \max(-1, -r)$.
	Thus, it is sufficient to prove the claim for the two special cases $\alpha=-1$ and $u=0$.

	\smallskip
	\noindent {\it Case 1:} ($\alpha=-1$)
	\par\noindent
	In this case we have that $\min(1, u - \alpha) = 1$, and that
	\begin{align*}
		c & = 1 - i\rho\sigma u                                                 \\
		d & = \sqrt{1 + (1-\rho^2)u^2\sigma^2 + i u (\sigma^2 - 2 \rho\sigma)}.
	\end{align*}
	Since $\Re(d^2)>0$, we have that $\Re(d)> |\Im(d)|$.
	The claim is true in this case, as a consequence of the inequalities below
	\begin{align*}
		\Re((c + d) (1 + i)) & = \Re(c) - \Im(d) + \Re(d) - \Im(d) \\
		                     & \ge 1 + \rho\sigma u                \\
		                     & \ge 1.
	\end{align*}

	\smallskip
	\noindent {\it Case 2:} ($u=0$)
	\par\noindent
	In this case we have that $\min(1, u-\alpha)=-\alpha$, and both $c$ and $d$ are real.
	It follows that
	\begin{align*}
		f(\alpha, \sigma, \rho) & := \Re((c+d)(1+i))                                                                                  \\
		                        & = c+d                                                                                               \\
		                        & = 1 - (\alpha + 1)\rho\sigma + \sqrt{(1 - (\alpha + 1)\rho\sigma)^2 - \sigma^2 \alpha(\alpha + 1)}.
	\end{align*}
	It is immediate to show that $f(\alpha, \sigma, \rho)\ge 0$, showing that the claim is true for $\alpha=0$.
	We may therefore consider the case $-1\le \alpha <0$.

	We have
	\[
		\partial_\rho f = -(\alpha + 1)\sigma \frac{f}{d} \le 0.
	\]
	Furthermore, one can easily show that, for $-1\le \alpha < 0$ fixed, the function $f(\alpha, \sigma, 1)$ has a global minimum at $\sigma=2$.
	This implies that
	\[
		f(\alpha, \sigma, \rho)\ge f(\alpha, 2, 1) = -2\alpha,
	\]
	concluding the proof of the Proposition.
\end{proof}

\begin{bremark}
	Proposition \ref{prop:bound_kappa} shows that there exists a constant $C$ so that
	\[
		\left|\frac{\kappa}{c+d}\right|\le C \max\left(1,\frac{1}{u - \alpha}\right).
	\]
	The explicit value $C=\sqrt{2}$ is not optimal, but it is sufficiently small to ensure that the Proposition is meaningful from a numerical perspective.
	We performed a brute-force search, finding that $C=\sqrt{2}/2$ may be the optimal value for this constant.
	Note that, if $\kappa=1$, $-0.5\le\alpha\le 0$, $u=-\alpha$, $\sigma=2$ and $\rho=1$, we have that $c+d=-2\alpha(1 + i)$, thus showing that the constant $C$ cannot be smaller than this number.
\end{bremark}


\section{Stable characteristic function -- Gradient}
\label{sec:gradient_derivations}

Calibrating the Heston model to market values typically requires finding optimal parameters with respect to an error function, see \cite{Cui2017FullFastCalibHeston}.
The associated minimization problem can be solved efficiently by deriving an analytic expression for the gradient of the Heston characteristic function $\phi$ with respect to the parameters $x=(\kappa, \theta, \sigma, \rho, v_0)$.

Assume that $c, d, h, h_2$ and $h_3$ have been calculated as prescribed by Theorem \ref{theo:characteristic_stable}.
Then one can show that
\begin{align*}
	\nabla d               & =\frac{\nabla d^2}{2d}                                                         \\
	\nabla h               & = -\left(h_2 \cdot (d T + 1) + T^2\right)\nabla d                              \\
	\nabla (h_3 h + h_2 d) & = (1 + h_3)\nabla h - \frac{h \left(h_3 + f (1 + h_3)\right)}{f + f^2}\nabla f \\
	\nabla \phi            & = \phi \cdot \omega (\omega + i) \nabla \xi,
\end{align*}
where we define
\[
	f = \frac{(c-d)h}{2}.
\]
It follows that the gradient of the Heston characteristic function $\phi$ can be evaluated by using only basic arithmetic operations (addition, subtraction, multiplication, and division), in addition to the calculations required for the evaluation of $\phi$ itself.


\section{Asymptotic decay of the pricing integrand}
\label{sec:asymptotic_decay}

The behaviour of $\psi_\alpha$  in the limit $u\to+\infty$ is described in \cite{KahlJackel2005NotSoComplexHeston} and \cite{LordKahl2007SemiAnalOpt}.
Note that the choice of Black--Scholes control variate does not influence the asymptotics derived in those two papers, since $\phi_{BS}=O(e^{-\tilde c u^2})$ for some $\tilde c>0$.

\begin{proposition}
	\label{prop:limit_infty}
	Assume that $|\rho|< 1$.
	Then when $u\to\infty$
	\begin{align*}
		\psi_\alpha(u)= O(e^{-c_\infty u}u^{-2}) &  & with &  & c_\infty =  \frac{v_0 + \kappa\theta T}{\sigma}\sqrt{1-\rho^2}.
	\end{align*}
\end{proposition}

For short maturities (i.e., $T\sim 0$) and certain values of Heston parameters, the value $|\psi_\alpha(u)|e^{c_\infty u}$ can become large for small $u$ before converging to $0$ as $u\to\infty$, as a consequence of Proposition \ref{prop:limit_infty}.
If the Black--Scholes control volatility is chosen as in \eqref{eq:bscontrol_definition}, proceeding as in the proof of Proposition \ref{prop:limit_zero}, one can show that for small values of $u$ we have that
\[
	\Re \log\phi(u) \sim -\frac{1}{2} \sigma_{BS}^2 T (u^2  -\alpha(\alpha + 1)).
\]
Therefore, if we redefine $c_\infty$ by
\begin{equation}
	\label{eq:scale}
	c_\infty:= \min\left(\frac{v_0 + \kappa\theta T}{\sigma}\sqrt{1-\rho^2}, \sigma_{BS}\sqrt{\frac{T}{2}}\right),
\end{equation}
we can still guarantee that $\psi_\alpha(u)=O(e^{-c_\infty u}u^{-2})$, while avoiding exploding behaviours for small values of $u$.
A similar approach is described also in \cite{LeFloch2019Filon}.

We conclude by analysing the asymptotic behaviour of $\log\phi(u - (\alpha + 1)i)$ for $u \to +\infty$ in the case $\rho=\pm1$.
The proof is trivial and thus not reported.
\begin{proposition}
	Assume that $\rho=\pm 1$ and write $\chi(u) = \Re\log \phi(u - (\alpha + 1)i)$.
	Then when $u\to\infty$
	\begin{equation*}
		\chi(u)=
		\begin{dcases}
			\begin{aligned}
				 & -\frac{\sqrt{2}}{2\sigma^2}(v_0 + \kappa\theta T) \sqrt{\sigma |\sigma - 2 \rho \kappa|} \sqrt{u} + o(\sqrt{u}) &  & \text{if } &  & \sigma \neq 2\rho\kappa             \\
				 & -\frac{\theta}{\sigma} \log{u} + o(\log{u})                                                                     &  & \text{if } &  & \sigma = 2\rho\kappa, \theta \neq 0 \\
				 & - v_0\frac{1 + \alpha (1 - e^{-\kappa T})}{2\kappa(1 - e^{-\kappa T})} + o(1)                                   &  & \text{if } &  & \sigma = 2\rho\kappa, \theta =0.
			\end{aligned}
		\end{dcases}
	\end{equation*}

\end{proposition}


\section{Control variate  -- Technical results}
In this section we introduce some technical results used in section~\ref{sec:control_variate}.

\begin{lemma}
	\label{lem:negative_xi}
	If $\omega\in i(a_-, a_+)$ is purely imaginary, then
	\[
		\xi(\omega) \le 0.
	\]
\end{lemma}
\begin{proof}
	Write $\omega=yi$.
	By Corollary \ref{cor:strip_regularity}, we are in the strip of regularity of the Heston model, therefore we must have that
	\[
		\xi(\omega)= -\frac{1}{y(y+1)}\log\left(\mathbb E\left[\left(\frac{S_T}{F_{T,0}}\right)^{-y}\right]\right).
	\]
	It follows that $\xi(\omega)$ is real.
	If $a_-<y<-1$ or $0< y< a_+$, then the function $\phi(x)=x^{-y}$ is convex and by Jensen's inequality we have that
	\[
		\mathbb E\left[\left(\frac{S_T}{F_{T,0}}\right)^{-y}\right]\ge \left(\mathbb E\left[\frac{S_T}{F_{T,0}}\right]\right)^{-y}= 1,
	\]
	and therefore that $\xi(\omega) \le 0$. Note that the last equality follows from the fact that $F_{T,t}$ is a martingale in the Forward measure.

	For $-1<y<0$ the function $\phi(x)=x^{-y}$ is concave, and one can again obtain that $\xi(\omega)\le 0$.
	Since the function $\xi$ is holomorphic in a neighbourhood of the points $0$ and $-i$, the result follows by continuity.
\end{proof}

\subsection{Proof of Proposition \ref{prop:limit_zero}}
\label{sec:proof_of_proposition_ref_prop_limit_zero}
\begin{proof}[Proof of Proposition \ref{prop:limit_zero}]
	Let $\omega_u=u -(\alpha + 1)i$ and rewrite $\psi_\alpha$ as
	\begin{align*}
		\psi_\alpha(u) & = 	\frac{e^{\omega_u(\omega_u + i)\xi(\omega_u)} - e^{-\frac{1}{2}\omega_u(\omega_u + i)\sigma^2_{BS}T}}{\omega_u(\omega_u + i)}                                                          \\
		               & = e^{-\frac{1}{2}\omega_u(\omega_u + i)\sigma^2_{BS}T}\frac{e^{\omega_u(\omega_u + i)\left(\xi(\omega_u) + \frac{1}{2}\sigma^2_{BS}T\right)} - 1}{\omega_u(\omega_u + i)}                 \\
		               & \sim e^{-\frac{1}{2}\omega_u(\omega_u + i)\sigma^2_{BS}T}\left(\xi(\omega_u) + \frac{1}{2}\sigma^2_{BS}T\right) + O\left(\left(\xi(\omega_u) - \frac{1}{2}\sigma^2_{BS}T\right)^2\right).
	\end{align*}
	By Theorem \ref{theo:characteristic_stable}, the function $\xi$ is holomorphic in a neighbourhood of $-(\alpha + 1)i$, and thus
	\[
		\xi(\omega_u) + \frac{1}{2}\sigma^2_{BS}T = \xi'(-(\alpha + 1)i) u + O(u^2).
	\]
	Since $\psi_\alpha$ is an analytic function, we must also have that
	\[
		\psi_\alpha'(0) = e^{\frac{1}{2}\alpha(\alpha + 1)\sigma^2_{BS}T}\xi'(-(\alpha + 1)i).
	\]
	Since $x\mapsto \xi(ix)$ is a real function  in a neighbourhood of $x_0=-(\alpha + 1)$, all its derivatives must be real.
	This implies that $\xi'(-(\alpha + 1)i)$ is purely imaginary, and therefore that $\psi_\alpha'(0)$ is also purely imaginary.
	We conclude by noticing that  $\Psi'(0)= 0$ as a consequence of the equality
	\begin{align*}
		\Psi'(u) & = \frac{d}{du}\left(\cos(ux)\Re\psi_\alpha(u) + \sin(ux)\Im\psi_\alpha(u)\right)                                               \\
		         & =\sin(ux)\left(-x\Re\psi_\alpha(u) + \Im\psi_\alpha'(u)\right) + \cos(ux)\left(\Re\psi_\alpha'(u) + x\Im\psi_\alpha(u)\right).
	\end{align*}
\end{proof}


\section{Quadrature methods for Heston Model pricing}
\label{sec:quadrature_methods}
A Gaussian quadrature rule is a numerical integration method constructed to yield exact results for polynomials.
In the general form, given an interval $(a, b)$ and a weight function $\omega$, an $N$-point  Gaussian quadrature rule approximates the weighted integral of a function $f$ as
\[
	\int_a^b f(u)\omega(u)du \approx \sum_{n=1}^N w_n f(u_n).
\]
The nodes $u_n$  are the zeros of a polynomial $p_N$ which is orthogonal to all polynomials of degree strictly less than $N$.
The weights $w_i$ are chosen so that the formula is exact for polynomials of degree up to $2N-1$.

In Table \ref{tab:gaussian_quadrature} we report three common quadrature methods, alongside their intervals and weight functions.
For our analysis we will only consider these three methods.
\begin{table}[ht]
	\caption{Common Gaussian quadrature rules with their respective weight functions and intervals.}
	\label{tab:gaussian_quadrature}
	\centering
	\begin{tabular}{|Sl|Sl|Sl|}
		\hline
		Interval      & $\omega(x)$              & Name             \\ \hline
		$[-1, 1]$     & $1$                      & Gauss--Legendre  \\
		$(-1, 1)$     & $\frac{1}{\sqrt{1-x^2}}$ & Chebyshev--Gauss \\
		$[0, \infty)$ & $e^{-x}$                 & Gauss--Laguerre  \\ \hline
	\end{tabular}
\end{table}

Given a bounded and continuous function $f:[0, \infty) \to \mathbb R$, the three quadrature rules above can be used to approximate the integral
\begin{equation}
	\label{eq:integral_quadrature}
	I = \int_0^\infty e^{-c u} f(u) du.
\end{equation}
Note that by Proposition \ref{prop:limit_infty}, there is a clear relationship between the integral above and the evaluation of option prices under the Heston model \eqref{eq:heston_control}.
There are two natural changes of variables which can be used to rewrite $I$ in a form suitable for one of the Gaussian quadrature rules of Table \ref{tab:gaussian_quadrature}.
The first is  $u = x/c$, which directly leads to the Gauss--Laguerre quadrature formula.
The second change of variable is $u = \lambda(x) := -\log((1+x)/2)/c$, which leads to the formulae
\begin{align*}
	I & = \frac{1}{2c}\int_{-1}^1 f\left(\lambda(x)\right) dx                                          \\
	  & = \frac{1}{2c}\int_{-1}^1\frac{1}{\sqrt{1-x^2}}\cdot \sqrt{1-x^2} f\left(\lambda(x)\right) dx.
\end{align*}
The first integral can be approximated using the Gauss--Legendre quadrature rule, and the second using the Chebyshev--Gauss quadrature rule.
The advantage of using the Chebyshev--Gauss quadrature is that nodes can be computed explicitly.
Its disadvantage is that the multiplication by $\sqrt{1-x^2}$ may introduce discontinuities of the derivative of the quadrature function at $\pm 1$, which reduces the precision of the quadrature rule.

Similarly to what is done in \eqref{eq:scale_mu}, given $0<\mu\le1$ one can write \eqref{eq:integral_quadrature} as
\[
	I = \int_0^\infty e^ {-\mu c u} e^{- (1 - \mu)cu} f(u) du = \int_0^\infty e^ {-\tilde c u} \tilde f (u ) du,
\]
where we write $\tilde c = \mu c$ and $\tilde f(u) = e^{- (1 - \mu)cu} f(u)$.
This approach increases the regularity of the quadrature function at the extremes of integration, and can improve the convergence of quadrature methods.

\begin{bremark}
	Using the change of variables above, one can estimate the Fourier integral
	\[
		I(x) = \int_0^\infty e^{-c u - i u x} g(u) du
	\]
	using one of the quadrature methods above.
	This is done by simply setting $f(u)=e^{-iux}g(u)$ in \eqref{eq:integral_quadrature}.
	However, as $|x|\to \infty$ the integrand becomes highly oscillatory, and one needs an increasing number of nodes to accurately approximate the integral.

	On the other hand, the Chebyshev method described in Section \ref{sec:chebapprox} can be also used to estimate the integral above, and this method generally outperforms quadrature methods for very large values of $x$.
\end{bremark}

We conclude this section by studying how Gaussian quadrature methods perform for pricing European call options under the Heston model via \eqref{eq:heston_control}.
We consider the test cases in Table \ref{tab:testcases}, and compare the quadrature methods in Table \ref{tab:gaussian_quadrature}, for $\mu\in \{0.5,  1\}$, and for different numbers of quadrature points $N \in \{32, 64, 128, 256\}$.
The damping parameter is always set to $\alpha=0$.
For each combination, call option prices are estimated for a grid of $10{\scriptstyle,}000$ log-equispaced strikes in the interval $[K_{min}, K_{max}]$, and the maximum absolute error with respect to exact prices is reported.

\begin{figure}[!t]
	\centering
	\includegraphics[width=\textwidth]{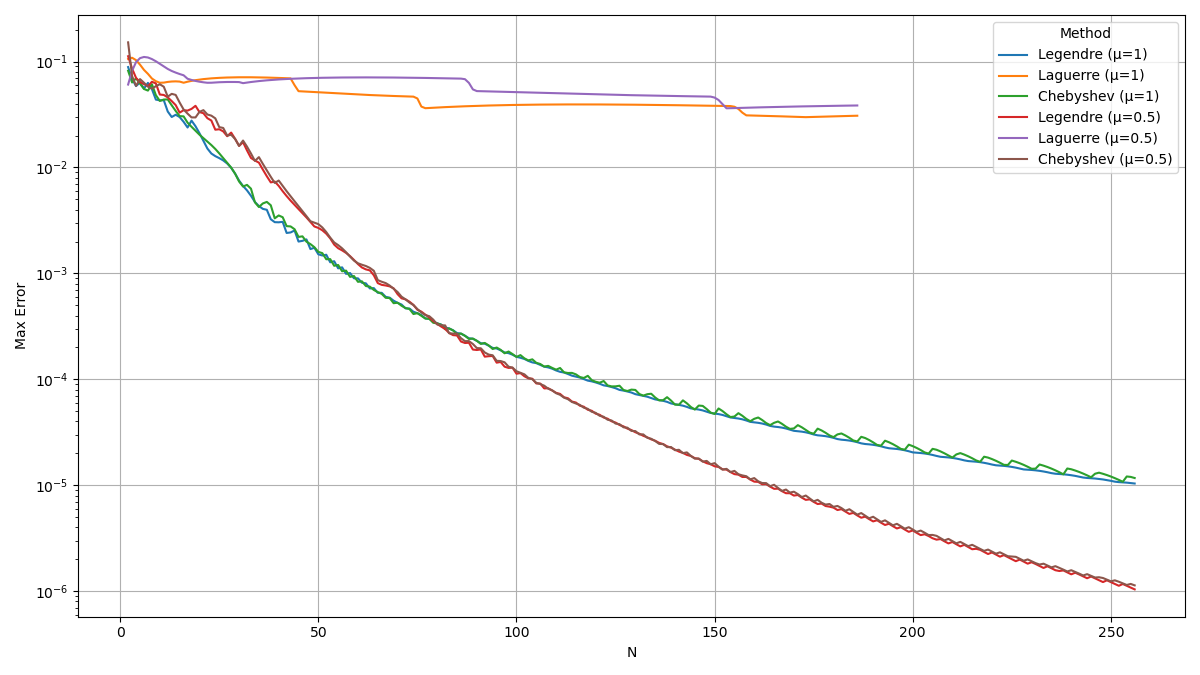}
	\caption{Maximum error for Gaussian quadrature methods (ID 2).}
	\label{fig:quadrature_test2}
\end{figure}

Test results are reported in Table \ref{tab:quadrature_methods_analysis}, and a plot of the maximum error is reported for test ID 2 in Figure \ref{fig:quadrature_test2}.
Our analysis shows that Chebyshev--Gauss and Gauss--Legendre quadratures perform similarly, while Gauss--Laguerre performs worse\footnote{For $N=256$ the calculation of Gauss--Laguerre quadrature weights and nodes failed and results are not reported.}.
For small $N$ setting $\mu=1$ is preferable, while for larger $N$ using $\mu=0.5$ leads to better results.
Finally, as $N$ increases, it becomes increasingly difficult to estimate quadrature weights and nodes for Gauss--Laguerre and Gauss--Legendre methods, due to numerical instability of the underlying algorithms.
On the other hand, for Chebyshev--Gauss this is not a problem, since nodes and weights can be computed explicitly.
For these reasons, Chebyshev--Gauss (with $\mu=0.5$) is the preferred quadrature method for the analysis in Section \ref{sec:numericalresults}.

\begin{table}[ht]
	\caption{Performance of different quadrature method. For each test ID and number $N$ of quadrature points, the best performing method is highlighted.}
	\label{tab:quadrature_methods_analysis}
	\centering
	\begin{tabular}{|Sl|Sl||Sc|Sc|Sc|Sc|Sc|Sc|}
		\hline
		\multirow{2}{*}{ID} & \multirow{2}{*}{$N$} & \multicolumn{2}{Sc|}{Chebyshev--Gauss}   & \multicolumn{2}{Sc|}{Gauss--Laguerre}    & \multicolumn{2}{Sc|}{Gauss--Legendre}                                                                                                   \\
		\cline{3-8}
		                    &                      & $\mu=1$                                  & $\mu=0.5$                                & $\mu=1$                               & $\mu=0.5$ & $\mu=1$                                  & $\mu=0.5$                                \\
		\hline
		1                   & 32                   & 2.1e-04                                  & 4.0e-04                                  & 3.2e-02                               & 6.7e-02   & \cellcolor[HTML]{D9D9D9}\textbf{1.8e-04} & 4.4e-04                                  \\
		2                   & 32                   & 6.9e-03                                  & 1.6e-02                                  & 7.1e-02                               & 6.3e-02   & \cellcolor[HTML]{D9D9D9}\textbf{6.1e-03} & 1.4e-02                                  \\
		3                   & 32                   & \cellcolor[HTML]{D9D9D9}\textbf{3.4e-03} & 5.6e-03                                  & 4.2e-02                               & 5.6e-02   & 3.4e-03                                  & 5.5e-03                                  \\
		4                   & 32                   & 1.1e-04                                  & 2.3e-05                                  & 5.1e-03                               & 1.5e-02   & 1.2e-04                                  & \cellcolor[HTML]{D9D9D9}\textbf{2.1e-05} \\
		\hline
		1                   & 64                   & 2.0e-05                                  & 1.7e-05                                  & 1.4e-02                               & 3.2e-02   & 2.1e-05                                  & \cellcolor[HTML]{D9D9D9}\textbf{1.6e-05} \\
		2                   & 64                   & \cellcolor[HTML]{D9D9D9}\textbf{7.0e-04} & 1.1e-03                                  & 4.8e-02                               & 7.1e-02   & 7.3e-04                                  & 9.6e-04                                  \\
		3                   & 64                   & 3.4e-04                                  & 2.6e-04                                  & 3.4e-02                               & 4.2e-02   & 3.7e-04                                  & \cellcolor[HTML]{D9D9D9}\textbf{2.2e-04} \\
		4                   & 64                   & 1.4e-05                                  & \cellcolor[HTML]{D9D9D9}\textbf{7.6e-07} & 1.9e-04                               & 2.8e-03   & 1.3e-05                                  & 8.4e-07                                  \\
		\hline
		1                   & 128                  & 2.4e-06                                  & \cellcolor[HTML]{D9D9D9}\textbf{5.4e-07} & 3.5e-03                               & 1.5e-02   & 2.6e-06                                  & 5.6e-07                                  \\
		2                   & 128                  & 7.8e-05                                  & 3.5e-05                                  & 3.9e-02                               & 4.8e-02   & 7.7e-05                                  & \cellcolor[HTML]{D9D9D9}\textbf{3.4e-05} \\
		3                   & 128                  & 4.2e-05                                  & 7.5e-06                                  & 2.8e-02                               & 3.4e-02   & 4.7e-05                                  & \cellcolor[HTML]{D9D9D9}\textbf{7.4e-06} \\
		4                   & 128                  & 1.6e-06                                  & 3.1e-08                                  & 4.8e-07                               & 5.1e-05   & 1.8e-06                                  & \cellcolor[HTML]{D9D9D9}\textbf{3.0e-08} \\
		\hline
		1                   & 256                  & 3.5e-07                                  & \cellcolor[HTML]{D9D9D9}\textbf{1.7e-08} &                                       &           & 3.7e-07                                  & 1.7e-08                                  \\
		2                   & 256                  & 1.2e-05                                  & 1.1e-06                                  &                                       &           & 1.0e-05                                  & \cellcolor[HTML]{D9D9D9}\textbf{1.0e-06} \\
		3                   & 256                  & 6.4e-06                                  & 2.4e-07                                  &                                       &           & 6.9e-06                                  & \cellcolor[HTML]{D9D9D9}\textbf{2.4e-07} \\
		4                   & 256                  & 2.3e-07                                  & \cellcolor[HTML]{D9D9D9}\textbf{1.3e-09} &                                       &           & 2.3e-07                                  & 1.3e-09                                  \\
		\hline
	\end{tabular}
\end{table}

\section{The COS method}
\label{sec:cosine_improvements}

The Fourier cosine expansion (COS) method was introduced in \cite{FangOosterlee2009COS} and was developed to efficiently price options with various payoff structures.
The core idea of the COS method is to approximate the probability density function of a process via its cosine expansion, and to use this approximation for pricing a derivative with given payoff.
This is possible since the probability density function and the characteristic function are a Fourier pair, and therefore the coefficients of the cosine expansion can be expressed in terms of the values of the characteristic function.

More concretely,  given a sufficiently large truncation range $[a, b]\subset \mathbb R$, the formula for a European put option price is given by
\begin{align*}
	P(F, K, T) & = K e^{-rT} \sideset{}{'}\sum_{k=0}^{N-1}\Re\left\{\phi\left(\frac{k\pi}{b - a}\Big| x\right)e^{-ik\pi\frac{a}{b-a}}\right\}U_{put, k}                                                                                                 \\
	U_{put, k} & =\frac{2}{b-a}\left(\frac{e^a- \cos\left(\frac{k\pi a}{b - a}\right) + \frac{k\pi}{b-a}\sin\left(\frac{k\pi a}{b-a}\right)}{1 + \left(\frac{k\pi}{b-a}\right)^2} -\frac{\sin\left(\frac{k\pi a}{b-a}\right)}{\frac{k\pi}{b-a}}\right),
\end{align*}
where
\[
	\phi(\omega| x) = \int_\mathbb R e^{i\omega y} f(y|x)dy
\]
and $f(y|x)$ denotes the conditional probability density function where $y=\log(S_T/K)$, $x=\log(K/F)$, and $F=F_{0,T}$.
We remark that in \cite{FangOosterlee2009COS} the authors define the variable $x=\log(S_0/K)$ instead, but our formulation is equivalent up to changing the sign of $x$ and up to working with the forward measure instead of the risk-neutral measure.
We choose a different convention for $x$ (and not $y$) in order to be consistent with what done in Section \ref{sec:background}.

In \cite{FangOosterlee2009COS} the authors describe a method to select the truncation range $[a, b]$ based on the cumulants of the process, but alternative methods can be found in \cite{Junike2022TruncationCOS}.

If the forward process follows the Heston model, then we have
\[
	\phi(\omega | x) = \phi(\omega)e^{-i\omega x},
\]
where $\phi(\omega)$ is given as in Section \ref{sec:characteristic}.
It follows that the put price formula under the Heston model can be rewritten as
\[
	P(F, K, T) = K e^{-rT} \sideset{}{'}\sum_{k=0}^{N-1}\Re\left\{\phi\left(\frac{k\pi}{b - a}\right)e^{ik\pi\frac{-x-a}{b-a}}\right\}U_{put, k}.
\]
In \cite{FangOosterlee2009COS} the authors derive a similar formula for call option prices.
Unlike the put option formula, the call option formula is very sensitive to the choice of truncation interval (see \cite[Remark 5.2]{FangOosterlee2009COS}).
For this reason, call option prices are usually derived via call-put parity.
We propose an alternative method for obtaining call option prices for the Heston model in \ref{sub:alternative_formula_for_call_option_prices}.

\subsection{Alternative formula for call option prices}
\label{sub:alternative_formula_for_call_option_prices}

In this section we derive an alternative formula for pricing call options using the COS method.
The derivation is similar to \cite{wang2017pricingeuropeanoptionsstable}, and it is reported for the sake of completeness.
Note that we will work using the same notation as in \cite{FangOosterlee2009COS}, with the only exception that we use the forward measure, and that we write $x=\log(K/F)$.

Let $f$ and $\phi$ denote the probability density function and the characteristic function of the Heston model \eqref{eq:heston}.
We have that
\[
	f(y|x) = \frac{1}{2\pi}\int_{\mathbb R}e^{-i u y} \phi(u|x)du.
\]
By Corollary \ref{cor:strip_regularity}, the strip of regularity of the Heston model includes points of the form $a_-< \Im \omega < a_+$ for some $a_- < -1$ and $a_+> 0$.

Characteristic functions satisfy the symmetric relation $\phi(\omega) = \overline{\phi(-\overline{\omega})}$.
It follows that, as long as $\phi(\omega)\to 0$ for $\Re\omega\to \infty$, we also have that $\phi(\omega)\to 0$ for $\Re\omega \to -\infty$.
Assume that $|\rho|<1$, and recall that in this case the characteristic function converges exponentially to zero for $\Re\omega\to\infty$ (see \cite{KahlJackel2005NotSoComplexHeston} and \cite{LordKahl2007SemiAnalOpt}).

By Cauchy's theorem, it follows that for all $-1\le \alpha \le 0$ we have that
\[
	f(y|x)=\frac{e^{-(\alpha + 1)y}}{2\pi}\int_\mathbb R e^{-i u y}\phi(u -(\alpha + 1)i|x)du= e^{-(\alpha + 1)y}f_{\alpha}(y|x).
\]
We will write $f_\alpha(y|x) = e^{-(\alpha + 1)x} f(y|x)$.
Note that $f_\alpha(y|x)$ and $\phi_\alpha(u)=\phi(u -(\alpha + 1)i|x)$ form a Fourier pair, and therefore one can apply the same machinery as in \cite{FangOosterlee2009COS} using $f_\alpha$ and $\phi_\alpha$ instead of $f$ and $\phi$.
It follows that the function $f_\alpha(y|x)$ for $y\in [a,b]$ can be expressed via its cosine expansion
\[
	f_\alpha(y|x) = \sideset{}{'}\sum_{k=0}^{\infty}A_{\alpha, k}(x)\cos\left(k \pi \frac{y-a}{b-a}\right),
\]
where $A_{\alpha, k}(x)$ can be approximated as
\begin{align*}
	A_{\alpha, k}(x) & \sim \frac{2}{b-a}\Re\left\{\phi_\alpha\left(\frac{k\pi}{b-a}\Big| x\right)e^{-ik\pi\frac{a}{b-a}}\right\}                    \\
	                 & =\frac{2}{b-a} e^{(\alpha + 1)x}\Re\left\{\phi\left(\frac{k\pi}{b-a}-(\alpha + 1) i\right)e^{ik\pi\frac{-x -a}{b-a}}\right\}.
\end{align*}

If $v(y, T)$ denotes the payoff of a call option at time $T$, then the call option price can be approximated as
\begin{align*}
	C(F, K, T) & \sim e^{-rT}\int_a^b v(y, T)f(y|x) dy                                                                                                    \\
	           & = e^{-rT} \sideset{}{'}\sum_{k=0}^{\infty}A_{\alpha, k}(x)\int_a^b v(y, T) e^{-(\alpha + 1)y}\cos\left(k \pi \frac{y-a}{b-a}\right)dy    \\
	           & = e^{-rT} \sideset{}{'}\sum_{k=0}^{\infty}A_{\alpha, k}(x) K\int_0^b (e^y - 1)e^{-(\alpha + 1)y}\cos\left(k \pi \frac{y-a}{b-a}\right)dy \\
	           & = e^{-rT} \sideset{}{'}\sum_{k=0}^{\infty}A_{\alpha, k}(x) K U^\alpha_{call, k}.
\end{align*}

The $U^\alpha_{call, k}$ coefficients can be written as
\[
	U^\alpha_{call, k} = \frac{2}{b- a}\int_0^b (e^{-\alpha y} - e^{-(\alpha + 1)y})\cos\left(k \pi \frac{y-a}{b-a}\right)dy,
\]
which admits a closed-form solution.
Note however that if $\alpha < 0$, the term $e^{-\alpha y}$ is unbounded, which creates sensitivity with respect to the choice of the truncation interval $[a, b]$.
For this reason we will now consider the choice $\alpha = 0$.
In this case we have that
\begin{align*}
	U^0_{call, k} & = \frac{2}{b- a}\int_0^b (1 - e^{-y})\cos\left(k \pi \frac{y-a}{b-a}\right)dy            \\
	              & =\frac{2}{b- a}\int_{-b}^0 (1 - e^{y})\cos\left(-k \pi \frac{y + a}{b-a}\right)dy        \\
	              & =\frac{2}{b- a}\int_{-b}^0 (1 - e^{y})\cos\left(k\pi -k \pi \frac{y + b}{b-a}\right)dy   \\
	              & =(-1)^k \frac{2}{b- a}\int_{-b}^0 (1 - e^{y})\cos\left(k \pi \frac{y + b}{b-a}\right)dy,
\end{align*}
which coincides with the expression $(-1)^k U_{put, k}$ given in \cite{FangOosterlee2009COS}, up to changing the truncation range to $[-a, -b]$.

We conclude that the price of a call option can be expressed as
\[
	C(F, K, T) = F e^{-rT} \sideset{}{'}\sum_{k=0}^{N-1}\Re\left\{\phi\left(\frac{k\pi}{b - a} - i\right)e^{ik\pi\frac{-x-a}{b-a}}\right\}U^0_{call, k}.
\]
Furthermore, this formulation is stable with respect to the choice of the truncation range, and thus can be used directly for calculating call option prices.

\printbibliography

\end{document}